\documentclass[11pt]{amsart}
\usepackage[dvipsnames,svgnames,x11names]{xcolor}
\usepackage{textgreek,bbm,url,graphicx,verbatim,amssymb,enumerate,stmaryrd,booktabs,mathtools,microtype,mathabx,}

\usepackage{amsmath, amsthm, amssymb}
\usepackage{amsfonts}
\usepackage[pagebackref,colorlinks,citecolor=Mahogany,linkcolor=Mahogany,urlcolor=Mahogany,filecolor=Mahogany]{hyperref}
\usepackage[capitalize]{cleveref}
\usepackage{float} 
\usepackage[mathscr]{euscript}
\usepackage{tikz,tikz-cd}
\usetikzlibrary{matrix,calc,positioning,arrows,decorations.pathreplacing,patterns,arrows}
\usepackage{mathabx}
\usepackage{fancyhdr}
\usepackage{parskip}
\usepackage[a4paper,
         bindingoffset=0.2in,
         left=0.8in,
         right=1in,
         top=1in,
         bottom=1in,
         footskip=.25in,
         headheight=15pt]{geometry}
\usepackage{enumitem}
\setlist[enumerate,1]{label=\textup{(\arabic*)}}

\makeatletter
\DeclareFontFamily{OMX}{MnSymbolE}{}
\DeclareSymbolFont{MnLargeSymbols}{OMX}{MnSymbolE}{m}{n}
\SetSymbolFont{MnLargeSymbols}{bold}{OMX}{MnSymbolE}{b}{n}
\DeclareFontShape{OMX}{MnSymbolE}{m}{n}{
    <-6>  MnSymbolE5
   <6-7>  MnSymbolE6
   <7-8>  MnSymbolE7
   <8-9>  MnSymbolE8
   <9-10> MnSymbolE9
  <10-12> MnSymbolE10
  <12->   MnSymbolE12
}{}
\DeclareFontShape{OMX}{MnSymbolE}{b}{n}{
    <-6>  MnSymbolE-Bold5
   <6-7>  MnSymbolE-Bold6
   <7-8>  MnSymbolE-Bold7
   <8-9>  MnSymbolE-Bold8
   <9-10> MnSymbolE-Bold9
  <10-12> MnSymbolE-Bold10
  <12->   MnSymbolE-Bold12
}{}

\let\llangle\@undefined
\let\rrangle\@undefined
\DeclareMathDelimiter{\llangle}{\mathopen}%
                     {MnLargeSymbols}{'164}{MnLargeSymbols}{'164}
\DeclareMathDelimiter{\rrangle}{\mathclose}%
                     {MnLargeSymbols}{'171}{MnLargeSymbols}{'171}
\makeatother

\def\XXint#1#2#3{{\setbox0=\hbox{$#1{#2#3}{\int}$ }
\vcenter{\hbox{$#2#3$ }}\kern-.6\wd0}}

\newtheorem{theorem}{Theorem}[section]
\newtheorem{lemma}[theorem]{Lemma}
\newtheorem{proposition}[theorem]{Proposition}
\newtheorem{corollary}[theorem]{Corollary}
\newtheorem*{corollary*}{Corollary}

\newtheorem{example}[theorem]{Example}
\newtheorem{atheorem}{Theorem}

\theoremstyle{definition}
\newtheorem{definition}[theorem]{Definition}

\theoremstyle{remark}

\newtheorem{remark}[theorem]{Remark}

\newcommand{\subref}[2]{\hyperref[#2]{\ref{#1}.\ref{#2}}}

\numberwithin{equation}{section}
\crefname{equation}{}{}

\newcommand{\R}{\mathbb{R}}

\newcommand{\mc}[1]{\mathcal{#1}}

\newcommand{\SC}{\mathcal{S}}
\newcommand{\wt}{\widetilde}

\newcommand{\ang}[1]{\langle #1 \rangle}

\newcommand{\D}{\mathcal{D}}

\newcommand{\1}{\mathbf{1}}

\newcommand{\BMO}{\mathrm{BMO}}
\newcommand{\bmo}{\mathrm{bmo}}

\newcommand{\Hilb}{\mathcal{H}}

\definecolor{darkgreen}{HTML}{005239}

\author{Francesco D'Emilio}
\author{Nathan A. Wagner} 
\address{Nathan A. Wagner\hfill\break\indent 
 Department of Mathematical Sciences \hfill\break\indent 
George Mason University \hfill\break\indent 
4400 University Dr
  \hfill\break\indent 
Fairfax, VA 22030 USA}
\email{nwagner8@gmu.edu}
\address{Francesco D'Emilio\hfill\break\indent 
 Department of Mathematics \hfill\break\indent 
Washington University in St. Louis \hfill\break\indent 
One Brookings Drive
  \hfill\break\indent 
St. Louis, MO 63130 USA}
\email{demilio@wustl.edu}

\title{ Weighted $\BMO$ spaces and Bloom type inequalities in the nonhomogeneous setting}

\thanks{\begin{footnotesize}Francesco D'Emilio was partially supported by the Simons Foundation through a Graduate Dissertation Fellowship. Nathan A. Wagner was supported by National Science Foundation grant DMS 2549719. \end{footnotesize}}

\begin{document}
\begin{abstract}
We introduce various weighted BMO spaces for general locally finite Borel measures and study their properties and equivalences. In particular, we prove a weighted John-Nirenberg inequality for martingale BMO spaces and establish equivalences between two-weighted and Bloom BMO spaces under appropriate  conditions. As an application, we characterize the symbols $b$ such that two-weight estimates of the form $L^p(\sigma) \rightarrow L^p(\lambda)$, where $\sigma, \lambda$ are appropriate Muckenhoupt weights, hold for the commutator $[\Hilb, b]$, where $\Hilb$ is a previously studied dyadic model of the Hilbert transform. The characterization is in terms of a Bloom BMO space and an auxiliary $L^\infty$ jump condition that tracks differences between weighted averages. Finally, we establish direct sparse bounds for the commutator $[\Hilb, b]$, which allow us to prove quantitative two weight estimates. 

\end{abstract}
\maketitle


\section{Introduction}

\subsection{Bloom's inequality and nonhomogeneous measures}
A classical result of Coifman, Rochberg and Weiss \cite{CRW1976}
characterizes the space of $\BMO(\R)$ functions as the class of symbols for which the commutator $[H,b]f=H(bf)-bHf$ with the Hilbert
transform is bounded on $L^p(\R)$ for some, or equivalently all,
$1<p<\infty$. In 1985, Bloom \cite{Bloom85} obtained a two-weight version of this result.
More precisely, given $1<p<\infty$ and two Muckenhoupt weights
$\sigma,\lambda\in A_p(\R)$, Bloom proved that
\[
 \|[H,b]:L^p(\sigma)\to L^p(\lambda)\|
 \simeq \sup_I\frac{1}{\nu(I)}\int_I|b-b_I|\,dx,
 \qquad \nu=\left(\frac{\sigma}{\lambda}\right)^{1/p},
\]
where
$\nu(I)=\int_I\nu\,dx$ and $b_I$ denotes the Lebesgue average of
$b$ over $I$. In particular, if $\sigma=\lambda$,
the class of symbols is the same for every $A_p$ weight and every
$1<p<\infty$. Holmes, Lacey and Wick \cite{HLW16,HLW17} gave a dyadic
proof of Bloom's theorem and extended the characterization to the Riesz
transforms in higher dimensions. An important ingredient in their work
is the equivalence of several descriptions of Bloom $\BMO$, some of
which involve the two weights separately and arise naturally in the
study of paraproducts. See also \cite{HF2023,HLS2025}.

In this paper we study the analogous question for a dyadic Hilbert
transform $\Hilb$ on the real line equipped with a locally finite Borel
measure $\mu$, which we do not assume to be doubling. The first
difficulty arises already in the unweighted case. Let $\D$ be a dyadic grid on $\R$, 
denote by $\widehat I$ the parent of $I\in\D$ and write
$b_I=\langle b\rangle_I$ for the $\mu$-average of $b$.
Consider the two quantities
\[
 \sup_{I\in\D}\frac{1}{\mu(I)}\int_I |b-b_I|^p\,d\mu,
 \qquad
 \sup_{I\in\D}\frac{1}{\mu(I)}\int_I |b-b_{\widehat I}|^p\,d\mu.
\]
for $1\leq p <\infty$. For Lebesgue
measure the two quantities are equivalent, yet they are not if the underlying measure $\mu$ fails to be doubling. This distinction plays an
important role already in Treil's characterization of $L^p$ bounds for
paraproducts in the general martingale setting \cite{Tre13}.

For Haar shifts there is an additional difficulty, as the boundedness
of the operator itself depends on the underlying measure. This was
studied systematically by L\'opez-S\'anchez, Martell and Parcet
\cite{LSMP}, who identified a sufficient condition, later called ``balanced", to guarantee their $L^p$ boundedness. For balanced measures, Conde Alonso, Pipher and the
second author \cite{CAPW} obtained a modified sparse domination for the bilinear
forms associated with Haar shifts. In addition to the usual sparse
form, their estimates involve averages of the two functions over
different dyadic intervals, whose relative positions depend on the
complexity of the shift. These extra terms are needed because dyadic intervals separated by a bounded number of dyadic generations can nevertheless carry extremely different amounts of mass. This led to the introduction of
complexity-dependent weight classes, as the usual dyadic $A_p$ condition
is in general insufficient for weighted bounds. Benito-de la Cigo\~na,
Borges, Pasquariello and the authors \cite{BBDPW} subsequently proved
a pointwise version of this estimate in the more general form of a
convex body domination for vector-valued functions.

The particular dyadic Hilbert transform $\Hilb$ we consider interchanges the
Haar functions of dyadic siblings, up to a sign
\cite{DKPS2023,DP2023}. This Haar shift is known to characterize dyadic BMO in the Lebesgue setting, justifying its use as a dyadic model for the continuous Hilbert transform. Even more, a tensor product of two copies of this operator is known to characterize dyadic little BMO in the \emph{two parameter} Lebesgue setting \cite{DKPS2023}. Writing $I_-$ and $I_+$ for the children of $I$,
$I^s$ for its sibling and $h_I$ for the $L^2(\mu)$-normalized Haar
function on $I$, we have
\[
 \Hilb h_{I_-}=-h_{I_+},\qquad \Hilb h_{I_+}=h_{I_-}.
\]
Borges, Conde Alonso, Pipher
and the second author \cite{BCAPW25} showed that for $1<p<\infty$,
$p\ne2$, the boundedness of $\Hilb$ on $L^p(\mu)$ is equivalent to
the weaker \emph{sibling balanced} condition
\[
 m(I)\simeq m(I^s),\qquad
 m(I)=\frac{\mu(I_-)\mu(I_+)}{\mu(I)},\qquad I\in\D.
\]
They also proved that
$\|[\Hilb,b]\|_{L^2(\mu)\to L^2(\mu)}\lesssim\|b\|_{\BMO}$
and that the reverse inequality fails in general
\cite{BCAPW25}. Later, the authors
together with Lin and Wick in \cite{DLWW} proved that, for a sibling
balanced measure $\mu$ and $p^*=\max\{p,p'\}$,
$[\Hilb,b]$ is bounded on $L^p(\mu)$ if and only if
\[
 \sup_{I\in\D}\left(\frac{1}{\mu(I)}
     \int_I|b-b_I|^{p^*}\,d\mu\right)^{1/p^*}<\infty
 \qquad\text{and}\qquad
 \sup_{I\in\D}|\beta_I|<\infty,
\]
where
\[
 \beta_I=\int_I b h_I^2\,d\mu-\int_{I^s} b h_{I^s}^2\,d\mu.
\]
Notice that the averages in $\beta_I$ give more weight to the child
of smaller measure. For any $1<p<\infty$ this class of symbols was proved to be strictly bigger than martingale $\BMO$.

\subsection{Main results}
Given
$\sigma,\lambda\in A_p(\mu)$, let $\nu=(\sigma/\lambda)^{1/p}$.
We first study some classes of weighted spaces of functions of bounded mean oscillation.  For $1\le q<\infty$,
we define the two weight $\bmo$ space and the Bloom $\bmo$ space via the seminorms
\[
 \begin{aligned}
 \|b\|_{\bmo_p(\sigma,\lambda)}
 =\sup_{I\in\D}
   \left(\frac{1}{\sigma(I)}\int_I |b-b_I|^p\lambda\,d\mu\right)^{1/p},\qquad 
 \|b\|_{\bmo_{\nu,q}}
=\sup_{I\in\D}
   \left(\frac{1}{\nu(I)}\int_I |b-b_I|^q\nu^{1-q}\,d\mu\right)^{1/q}.
 \end{aligned}
\]
Following \cite{DLWW}, we refer to these oscillations as
\emph{self-centered}. Replacing $b_I$ by $b_{\widehat I}$ in the
two expressions above gives the martingale $\BMO$ spaces
$\BMO_p(\sigma,\lambda)$ and $\BMO_{\nu,q}$, respectively. We write
$\bmo_\nu=\bmo_{\nu,1}$ and $\BMO_\nu=\BMO_{\nu,1}$. Already in the unweighted case, these spaces are very different and heavily depend on the choice of center. In what follows, the class of weight $\widehat A_p$ is a subclass of $A_p$ introduced in \cite{BCAPW25}, that we will further describe later. Our first result, of John-Nirenberg type, demonstrates the robustness of the parent-centered BMO spaces pertaining to weighted equivalences and reveals additional obstacles requiring stronger assumptions in the self-centered case. 

\begin{atheorem}[Weighted $\BMO$ spaces]\label{intro:weighted-bmo}
Let $1<p<\infty$, $\sigma,\lambda\in A_p(\mu)$ and
$\nu=(\sigma/\lambda)^{1/p}$. Then
\[
 \|b\|_{\BMO_p(\sigma,\lambda)}\simeq\|b\|_{\BMO_\nu},
 \qquad
 \|b\|_{\bmo_\nu}\lesssim\|b\|_{\bmo_p(\sigma,\lambda)}
                  \lesssim\|b\|_{\BMO_\nu}.
\]
If, in addition, $\sigma,\lambda\in\widehat A_p(\mu)$, then the
equivalence
\[
 \|b\|_{\bmo_p(\sigma,\lambda)}\simeq\|b\|_{\bmo_{\nu,p}}
\]
holds for all $b$ if and only if $\nu\in A_{p'}(\mu)$.
\end{atheorem}

The parent-centered estimates follow from an oscillation lemma
which also yields a weighted John-Nirenberg inequality for $\BMO_\nu$. Such an oscillation inequality is roughly inspired by \cite[Lemma 5.1]{LORR2017}, which the respective authors used to obtain a direct sparse domination of commutators of BMO symbols with (continuous) Calder\'{o}n-Zygmund operators. For the self-centered equivalence we use a
transfer principle for Carleson sequences
(Proposition~\ref{prop:carleson-transfer}). The assumption on the
individual weights is important even when $\nu\equiv1$. Indeed, in
the Appendix we construct a sibling balanced measure, a weight
$w\in A_2(\mu)$ and a symbol $b$ for which
$\|b\|_{\bmo_{1,2}}=1$ but $\|b\|_{\bmo_2(w,w)}=\infty$.

The second main result relies on a more precise
characterization of two-weight bounds for the paraproduct
\[
 \Pi_b f=\sum_{I\in\D}\langle f\rangle_I\Delta_I b,
 \qquad \Delta_I b=\langle b,h_I\rangle h_I.
\]
In the unweighted case Treil \cite[Theorem~4.8(i)]{Tre13} characterized
the $L^p$ boundedness of $\Pi_b$ by a $p$-Carleson packing condition.
In the general two-measure setting, the characterization of Lai
and Treil \cite[Theorems~1.8 and~1.9]{LT18} involves an additional testing condition when
$p>2$. Motivated by Treil's result, we show that for $\sigma,\lambda\in A_p$ the condition
obtained by testing $\Pi_b$ on indicators of dyadic intervals suffices
for every $1<p<\infty$. More precisely, writing
$u=\sigma^{1-p'}$ and $v=\lambda^{1-p'}$, we prove in
Theorem~\ref{s4p:quadratic} that
\[
 \begin{aligned}
 \|\Pi_b:L^p(\sigma)\to L^p(\lambda)\|
 &\simeq\|b\|_{\bmo_p(\sigma,\lambda)},\\
 \|\Pi_b^\ast:L^p(\sigma)\to L^p(\lambda)\|
 &\simeq\|b\|_{\bmo_{p'}(v,u)}.
 \end{aligned}
\]
Here $\Pi_b^\ast$ denotes the adjoint with respect to $\mu$.
Neither estimate requires any balance assumption on $\mu$. Thus, in
the example just mentioned, $\Pi_b$ is bounded on $L^2(\mu)$ and
unbounded on $L^2(w)$, although the Bloom weight is the same in
both cases. This discrepancy does not arise in the classical case. The paraproduct decomposition allows us then to characterize Bloom type bounds for the commutator, extending the unweighted characterization in \cite{DLWW}.

\begin{atheorem}[Two-weight commutator bounds]\label{intro:commutator}
Let $\mu$ be sibling balanced, $1<p<\infty$ and
$\sigma,\lambda\in A_p(\mu)$. Suppose $\Hilb$ is bounded on both
$L^p(\sigma)$ and $L^p(\lambda)$. Then
\[
 \begin{aligned}
 \|[\Hilb,b]:L^p(\sigma)\to L^p(\lambda)\|
 &\simeq \|b\|_{\bmo_p(\sigma,\lambda)}
       + \|b\|_{\bmo_{p'}(v,u)}  +\sup_{I\in\D}|\beta_I|\,
       \frac{\|h_{I^s}\|_{L^p(\lambda)}}{\|h_I\|_{L^p(\sigma)}}.
 \end{aligned}
\]
In particular, if $\sigma,\lambda\in\widehat A_p(\mu)$ and
$\nu\in A_{(p^*)'}(\mu)$, where $p^*=\max\{p,p'\}$, then
\[
 \|[\Hilb,b]:L^p(\sigma)\to L^p(\lambda)\|
 \simeq\|b\|_{\bmo_{\nu,p^*}}+
        \sup_{I\in\D}\frac{|\beta_I|}{\langle\nu\rangle_I}.
\]
\end{atheorem}

The pairs $(\sigma,\lambda)$ and $(v,u)$ have the same Bloom
weight, since $(v/u)^{1/p'}=\nu$. Hence, under the assumptions of
the second assertion, Theorem~\ref{intro:weighted-bmo} identifies the
first two terms with $\|b\|_{\bmo_{\nu,p}}$ and
$\|b\|_{\bmo_{\nu,p'}}$, respectively. By H\"older's inequality the
larger of these is $\|b\|_{\bmo_{\nu,p^*}}$. Hence, under these weight assumptions, this result gives the two-weight characterization of commutator bounds asked about in
\cite[Section~4.3]{DLWW}, while taking $\sigma=\lambda=1$ recovers
the unweighted characterization.

Our last main result concerns quantitative weighted estimates. In
\cite{DLWW}, one-weight estimates for $[\Hilb,b]$ were obtained by
combining sparse bounds for the paraproducts with weighted estimates
for $\Hilb$. Here we prove a pointwise sparse domination directly for
the commutato inspired by \cite{LORR2017}, keeping the oscillations of $b$ in the sparse form.
As in \cite{LORR2017}, there are two ways in which the oscillation
enters the estimate. It can appear inside the average of $|f|$ or
at the point where the operator is evaluated. In our setting, the
average can be taken over an interval $I$ while the point $x$ belongs
to a different interval $J$ with $\widehat I=(\widehat J)^s$.
The corresponding terms give rise to a modified sparse form which we denote by $\mathcal E_{\mathcal S,b}(|f|)$. As usual in nonhomogeneous settings, these modified forms can not be controlled by classical analogues and require different estimates.
\begin{atheorem}[Direct sparse domination and Bloom type estimates]
\label{intro:sparse}
Let $\mu$ be atomless and sibling balanced and let
$b\in L^1_{\mathrm{loc}}(\mu)$. There exists $\eta>0$ such that for every
$f\in L^\infty(\mu)$ compactly supported in $I_0\in\D$, there is a
dyadic $\eta$-sparse family $\mathcal S=\mathcal S(f,b)$ such that
\[
 |[\Hilb,b]f(x)|\lesssim\mathcal E_{\mathcal S,b}(|f|)(x)
 \qquad\text{for $\mu$-a.e. }x\in I_0.
\]
Consequently, if $1<p<\infty$, $\sigma,\lambda\in A_p^s(\mu)$,
$\nu=(\sigma/\lambda)^{1/p}\in\widehat A_2(\mu)$ and $b\in\BMO_\nu$, then
\[
 \|[\Hilb,b]:L^p(\sigma)\to L^p(\lambda)\|
 \lesssim [\nu]_{\widehat A_2}
 \bigl([\sigma]_{A_p^s}[\lambda]_{A_p^s}\bigr)^{\max\{1,\frac{1}{p-1}\}}
 \|b\|_{\BMO_\nu}.
\]
\end{atheorem}
The weight class $A_p^s$ is recalled in
Definition~\ref{RevisedSibClass}.

\subsection*{Organization of the paper}
Section~\ref{sec:preliminaries} contains the preliminaries on weights
and sparse forms. Sections~\ref{sec:weighted-bmo}, \ref{sec:two-weight}
and~\ref{sec:direct-sparse} are devoted to the proofs of
Theorems~\ref{intro:weighted-bmo}, \ref{intro:commutator} and
\ref{intro:sparse}, respectively. The two counterexamples are given in
Propositions~\ref{prop:sec3-ordinary-a2-failure}
and~\ref{prop:hat-sharpness} in the Appendix.

\section{Preliminaries}\label{sec:preliminaries}
\subsection{Sparse Forms and the Dyadic Hilbert Transform} Let $\D$ denote the standard dyadic grid on $\R$. Given $I \in \D$, $I_{-}$ and $I_{+}$ refer to the left and right dyadic children of $I$, respectively, while $I^s$ refers to the dyadic sibling and $\widehat{I}$ to the dyadic parent. Here and henceforth, we assume that $\mu$ is a locally finite Borel measure on $\R$ which is nonzero on all dyadic intervals and additionally assigns infinite measure to each half-line. For $f \in L^1_{loc}(\mu)$ and $I \in \D$ denote the conditional expectation of $f$ on $I$ as
$$ \mathbb{E}_If= \langle f \rangle_I \mathbf{1}_I; \qquad \langle f \rangle_I= f_I= \frac{1}{\mu(I)}\int_I f \, d\mu $$ 
and the martingale differences \[ \Delta_I f(x) = \sum_{J \in \{I_+,I_-\}} (\langle f \rangle_J - \ang{f}_I) \1_J(x)= \langle f, h_I \rangle h_I(x).\]
Here $\{h_I\}_{I \in \D}$ is the standard, orthonormal Haar system for $L^2(\mu)$, which is unique up to a choice of sign. Recall that for $\mu$ as above, we write $m(I)$ to denote the quantity
$$m(I)= \dfrac{\mu(I_{-}) \mu(I_+)}{\mu(I)} \sim \min \{\mu(I_{-}), \mu(I_{+})\} $$ and \[h_I(x)= \sqrt{m(I)} \left( \frac{ 1_{I_+}(x)}{\mu(I_+)}-\frac{ 1_{I_-}(x)}{\mu(I_-)} \right). \]
Under the standing
infinite-mass assumptions, finite cancellative Haar sums are dense in $L^p(\mu)$ for $1<p<\infty$ and their Haar expansions converge unconditionally.

\begin{definition}
The \emph{dyadic Hilbert transform} $\Hilb$ is defined on $L^2(\mu)$ via
\begin{equation}
\Hilb f:= \sum_{I \in \D} \langle f, h_I \rangle h_{I^s}\cdot \textnormal{sign}(I), \quad f \in L^2(\mu).
\label{DyadicHilbDef}
\end{equation}
Here $\textnormal{sign}(I)=1$ for a right child and $-1$ for a left child.
\end{definition}

We say that a measure $\mu$ is \emph{sibling balanced} if there exists $\mu_b>0$ such that for every $I \in \D$:
\begin{equation}
\frac{1}{\mu_b}\, m(I^s) \leq m(I) \leq \mu_b \, m(I^s).
\end{equation}
It is well-known that the sibling balanced condition is
equivalent to a weak-type $(1,1)$ bound for $\Hilb$, or equivalently strong-type bounds for all (any) $1<p<\infty$ with $p \neq 2$ (see \cite[Proposition~1.2]{BCAPW25}).

We now introduce sparse families and sparse forms.
\begin{definition}[Carleson Sparse Collection]
We say a dyadic collection $\SC \subset \D$ is \emph{$\mu$-Carleson sparse} if there exists $C_\mu>0$ such that for any $I \in \D$, we have
\begin{equation}
\sum_{\substack{J \subseteq I:\\ J \in \SC}} \mu(J) \leq C_\mu \, \mu(I).
\end{equation}
\end{definition}
\begin{definition}[$\eta$-Sparse Collection]
Let $\eta \in (0,1)$. We say a dyadic collection $\SC \subset \D$ is \emph{$\eta$-sparse} if for each $I \in \SC$, there exists a $\mu$-measurable subset $E_I \subset I$ such that 
\begin{equation}
\mu(E_I) \geq \eta \, \mu(I), \quad \text{and} \quad E_I \cap E_J= \emptyset \text{ for all } I, J \in \SC \text{ with } I \neq J.
\end{equation}
    
\end{definition}
It is well known that when $\mu$ is atomless, the Carleson packing condition is equivalent to $\eta$-sparsity for some $\eta\in(0,1)$ (see \cite{Hanninen18} for the most general case).

If $\mathcal{S}$ is a sparse family and $f \in L^1(\mu)$ is nonnegative and compactly supported, we define
\begin{equation*}
         \begin{split}
        \mathcal{A}_{\mathcal{S}}(f)(x):=&\sum_{I \in \mathcal{S}} \langle f \rangle_I \,\textbf{1}_I(x), \quad
\mathcal{E}^{\mathcal{S}}_1(f)(x):= \sum_{\substack{I,J \in \mathcal{S}\\ \widehat{I}=(\widehat{J})^{s}}} \langle f \rangle_I \,\frac{m(\widehat{I})^{1/2} m(\widehat{J})^{1/2}}{\mu(J)} \textbf{1}_J(x),\\
\widetilde{\mathcal{E}}_{\mathcal{S}}(f)(x):=& \mathcal{A}_{\mathcal{S}}(f)(x)+\mathcal{E}^{\mathcal{S}}_1(f)(x).\\
         \end{split}
    \end{equation*}
    

\begin{theorem}[{\cite[Theorem~4.4]{DLWW}}]

Let $\mu$ be a locally finite, atomless Borel measure in $\R$ such that $\mu$ is sibling balanced. Then the dyadic Hilbert transform $\Hilb$ satisfies the following: there exists $\eta \in (0,1)$  such that for every $f \in L^1(\mu)$ compactly supported on $I_0 \in \D$, there exists a dyadic $\eta$-sparse family $\mathcal{S}= \mathcal{S}(f)$ such that for $\mu$ a.e. $x \in I_0$, 
\begin{equation}
|\Hilb f(x)| \lesssim \wt{\mathcal{E}}_{\mathcal{S}}(|f|)(x). \label{SparseMainHilb}
\end{equation}
    
\end{theorem}
The bilinear sparse domination for $\Hilb$ was proved in
\cite[Theorem~A.2]{BCAPW25}. For the pointwise approach to Haar
shifts see \cite{BBDPW}. The simplified form above is the one in
\cite[Remark~4.3 and Theorem~4.4]{DLWW}.

Let $\Hilb^\alpha$ denote the Haar shift operator $$\Hilb^\alpha f :=  \sum_{I \in \D} \alpha_I  \langle f, h_I \rangle h_{I^s}, \quad f \in L^2(\mu),$$ where $\alpha \in \ell^\infty$ is a sequence satisfying $\alpha_J \in \{0,1, -1\}$ for all dyadic $J$. We consider the maximal truncation operator:
$$\Hilb^{\alpha,*} f(x):= \sup_{\substack{(n_1, n_2) \in \mathbb{Z}^2: \\ n_1 \leq n_2}} |{\Hilb}_{n_1,n_2}^\alpha f(x)|, \qquad {\Hilb}_{n_1,n_2}^\alpha f:= \sum_{\substack{I \in \D:\\ 2^{{n_1}} \leq |I| \leq 2^{n_2}}} \alpha_I \, \langle f, h_I \rangle h_{I^s}.$$
If $\mu$ is sibling balanced, the weak type $(1,1)$ bound for
$\Hilb^{\alpha,*}$ follows by adapting the proof of
\cite[Proposition~2.13]{DLWW} to the sibling shift. We use the
Calder\'on--Zygmund decomposition in \cite[Lemma~2.11]{DLWW}
and obtain a bound independent of $\alpha$. As a consequence, if $f \in L^1(\mu)$, ${\Hilb}_{-N,N}^\alpha f \rightarrow \Hilb^\alpha f$ $\mu$-almost everywhere as $N \rightarrow \infty$. We will use this fact in the sequel.

\begin{remark}
It is clear the same result holds when $\Hilb^\alpha$ is replaced by a generic, finite complexity Haar shift and $\mu$ satisfies the balanced condition, but of course one will pick up constants depending on the complexity of the shift in question.
\end{remark}

For a weight $w$, we write $w(I)=\int_I w\,d\mu$. For $1<p<\infty$, we say that $w \in A_p(\mu)$ if \[ [w]_{A_p}:= \sup_{ I \in \D} \ang{w}_I \ang{w^{1-p'}}_I^{p-1} < \infty.\]
The dyadic maximal operator for $w\,d\mu$ is
\[
 M_{\D,w}f(x)=\sup_{I\ni x}\frac1{w(I)}\int_I|f|w\,d\mu,
 \qquad M_{\D}=M_{\D,1}.
\]
The martingale square function $S_\mu$ is given by 
\[ S_\mu f(x):= \left( \sum_{I \in \mc{D}} |\Delta_If(x)|^2\right)^{1/2}.\]

We shall use the standard weighted maximal and square-function estimates: for $w \in A_p(\mu)$
\begin{equation}\label{eq:weighted-martingale}
\begin{aligned}
 \left\|\left(\sum_j|M_{\D} f_j|^2\right)^{1/2}\right\|_{L^p(w)}
 &\lesssim\left\|\left(\sum_j|f_j|^2\right)^{1/2}\right\|_{L^p(w)},\\
 \|S_\mu f\|_{L^p(w)}&\simeq_{[w]_{A_p}}\|f\|_{L^p(w)}.
\end{aligned}
\end{equation}
The constants depend only on $p,[w]_{A_p}$. The square-function comparison follows by randomization from the weighted martingale multiplier estimates in \cite{TTV15,Lacey_2017}. For $p=2$,
see also \cite[Theorems~3.1 and~3.6]{DIPTV19} for direct square-function
estimates.
In general, Haar shifts in the nonhomogeneous settings need not be bounded on $L^p(w)$ when $w$ is merely an $A_p$ weight. For this reason, we need to introduce stronger weight classes.

\subsection{Stronger Weight Classes}
\begin{definition}\label{RevisedSibClass}
  A weight $w$ belongs to the class $A_p^{s}(\mu)$ if 
    \begin{equation*}
        [w]_{A_{p}^{s}(\mu)}:=\sup_{I, J\in \D}a_{p}(I,J)\langle w\rangle_{I} \langle w^{1-p'}\rangle_J ^{p-1}<\infty,
    \end{equation*}
    where 
    \begin{equation*}
        a_p(I,J)=\begin{cases}
            1, \text{ if }I=J,\\
              \left(\frac{m(\widehat{I})}{\mu(I)}\right)^{p-1}\frac{m(\widehat{J})}{\mu(J)} , \text{ if }\widehat{I}=(\widehat{J})^s,\\
             0, \text{ for any other case}.
        \end{cases}
    \end{equation*}
\end{definition}

The following proposition originates from the techniques to prove (qualitative) non-homogeneous weighted inequalities introduced in \cite{CAPW} together with the improved quantitative dependence provided in \cite{GL2026}. In particular, the arguments in \cite{GL2026} can be run in this setting, where a balanced measure is replaced by a sibling balanced measure, to recover the suitable analog of an $A_2$ theorem. We omit the details.
\begin{proposition} \label{prop:SparseFormWeightedBounds}
 Let $1<p<\infty$, suppose $\mu$ is a sibling balanced measure, and let $\SC \subset \D$ be a dyadic sparse collection. The operator $\wt{\mathcal{E}}^{\mathcal{S}}$ is bounded on $L^p(w)$ if  $w \in A_p^{s}$. Moreover, we have
 \begin{equation*}
\|\wt{\mathcal{E}}^{\mathcal{S}} f\|_{L^p(w)}  \lesssim [w]_{A_p^{s}}^{\max \{1, \frac{1}{p-1}\}}\|f\|_{L^p(w)}, \textnormal{ for all } f \in L^p(w).
\end{equation*}
The implicit constant in the above display can depend on $p$, sparsity parameter $\eta$, and sibling balance constant $\mu_b$. The class $A_p^{s}$ is also the sharp class for the sparse form $\widetilde{\mathcal{E}}_{\SC}$ in the sense that for any fixed sparsity parameter $\eta \in (0,1)$,
\begin{equation*}
[w]_{A_p^s}\lesssim \sup_{\mc{S} \, \eta-\textnormal{ sparse }}\|\wt{\mathcal{E}}_{\SC}\|_{L^p(w) \rightarrow L^p(w)}^p.
\end{equation*}
\end{proposition}

Given $b \in L^1_{\mathrm{loc}}(\mu)$ and nonnegative $f \in L^1(\mu)$, define the (commutator) sparsity forms:

\begin{equation*}
         \begin{split}
         \mathcal{A}_{\mathcal{S},b}(f)(x):= &\sum_{I \in \mathcal{S}} \langle f\,|b-b_{\widehat{I}}| \rangle_I \mathbf{1}_I(x), \quad
    \mathcal{A}_{\mathcal{S},b}^*(f)(x):= \sum_{I \in \mathcal{S}} |b(x)-b_{\widehat{I}}| \langle f\rangle_I \mathbf{1}_I(x), \\
\mathcal{E}_{\mathcal{S}, b}^{1}(f)(x):=&\sum_{\substack{I,J \in \mathcal{S}\\ \widehat{I}=(\widehat{J})^{s}}} \langle f \, |b-b_{\widehat{I}}| \rangle_I \,\frac{m(\widehat{I})^{1/2} m(\widehat{J})^{1/2}}{\mu(J)} \textbf{1}_J(x), \\ \mathcal{E}_{\mathcal{S}, b}^{1 *}(f)(x):=&\sum_{\substack{I,J \in \mathcal{S}\\ \widehat{I}=(\widehat{J})^{s}}} |b(x)-b_{\widehat{I}}| \langle f\rangle_I \,\frac{m(\widehat{I})^{1/2} m(\widehat{J})^{1/2}}{\mu(J)} \textbf{1}_J(x),\\ 
\mathcal{E}_{\mathcal{S}, b}(f)(x):=& \mathcal{A}_{\mathcal{S},b}(f)(x)+ \mathcal{A}_{\mathcal{S},b}^*(f)(x)+\mathcal{E}_{\mathcal{S},b}^1(f)(x)+\mathcal{E}_{\mathcal{S},b}^{1*}(f)(x).
         \end{split}
    \end{equation*}
These sparse forms reflect both the dyadic structure of the commutator and the non-homogeneous nature of the measure $\mu$. The (absolute) convergence of such sparse forms for appropriate symbols will be proved later. Here, $\mathcal{S}$ is any Carleson sparse collection of dyadic intervals.

\begin{definition}
Let $1<p<\infty.$ We say a weight $\nu$ belongs to the class $\widehat{A}_p$ if
\begin{equation}
[\nu]_{\widehat{A}_p}:= \sup_{ \substack{I \in \D \\ J \in \{I, I_{-},I_{+}, \widehat{I}\}}}  \langle \nu \rangle_I   \langle \nu^{1-p'}\rangle_J^{p-1}<\infty.
\end{equation}
\end{definition}


The following proposition is a quick consequence of the definition of $\widehat{A}_p$.

\begin{proposition}\label{NuInA2Hat}
Let $\sigma, \lambda \in \widehat{A}_p$, and let $\nu:= \left(\dfrac{\sigma}{\lambda}\right)^{1/p}$. Then $\nu \in \widehat{A}_2$, and moreover
$$[\nu]_{\widehat{A}_2} \leq [\sigma]_{\widehat{A}_p}^{1/p}\,[\lambda]_{\widehat{A}_p}^{1/p}. $$
\end{proposition}
\begin{proof}
This is immediate from H\"{o}lder's inequality and the definition of $\widehat{A}_p$.
\end{proof}
Balanced measures, a family of measures that are adapted to study Haar shifts operators, are a special subclass of sibling balanced measures. We recall the definition here. 
\begin{definition}[Balanced Measure]
Recall a locally finite Borel measure $\mu$ is \emph{balanced} with respect to a dyadic grid $\mc{D}$ if there exists $C\geq 1$ such that 
\begin{equation}
\dfrac{1}{C}
m(I) \, \leq m(\widehat{I}) \leq C\, m(I), \quad I \in \mc{D}. \end{equation}
Given a balanced measure $\mu$, we denote by $[\mu]_b$ the infimum of all such constants $C$.
\end{definition}
\begin{definition} \label{BalancedWeightDef}
  Recall that a weight $w$ with respect to a balanced measure $\mu$ is said to belong to the class $A_2^b$
 if 
    \begin{equation*}
        [w]_{A_{2}^{b}(\mu)}:=\sup_{I, J\in \D}b_{2}(I,J)\langle w\rangle_{I} \langle w^{-1}\rangle_J <\infty,
    \end{equation*}
    where 
    \begin{equation*}
        b_2(I,J)=\begin{cases}
            1, \text{ if }I=J,\\
              \frac{m(I)\, m(J)}{\mu(I)\, \mu(J)} , \text{ if }I \in \{(J^s)_{-}, \, (J^s)_{+}\} \textnormal{ or }J \in \{ (I^s)_{-}, \, (I^s)_{+}\} ,\\
             0, \text{ for any other case}.
        \end{cases}
    \end{equation*}
\end{definition}
For balanced measures we have $A_2^b\subseteq A_2^s$,
see \cite[Proposition~3.5]{BCAPW25} and \cite[Remark~4.3]{DLWW}.

We now discuss the dyadic reverse H\"{o}lder inequality. First, recall the following result.

\begin{theorem}[{\cite[Theorem~B(b)]{BCAPW25}}] \label{RHHat}
Let $1<p<\infty$ and $\nu \in \widehat{A}_p$. Then there exists an exponent $\gamma>1$, depending only on $p$ and $[\nu]_{\widehat{A}_p}$, so that for all $I \in \D$
$$ \left( \frac{1}{\mu(I)}\int_{I} \nu^\gamma \, d\mu \right)^{1/\gamma} \lesssim_\nu \frac{1}{\mu(I)}\int_I \nu \, d\mu.$$

\end{theorem}The first example we present here shows that the $A_2^{b}$ condition alone is not enough to guarantee a reverse H\"{o}lder inequality, which we believe may be of independent interest. 

\begin{example} \label{RHnotHat}
There exists an atomless, balanced measure $\mu$ and a weight $w \in A_2^{b}(\mu)$ such that $w$ does not satisfy a reverse H\"{o}lder inequality for any $\gamma>1$.
\end{example}
\begin{proof}
We sketch the construction, which is based on a modification of \cite[Theorem~3.7]{BCAPW25}.
Let $n=2m \in \mathbb{N}$ be even, for each such $n$ we build a balanced measure $\mu_n$ on $[0,1)$ with ``balanced characteristic" $[\mu_n]_{b} \sim 1$ and weight $w_n$ satisfying $[w_n]_{A_2^{b}} \lesssim 1$  with the implicit constants independent of $n$. However, we will see that for any $\gamma>1$,
\begin{equation}
\lim_{m \rightarrow \infty} \dfrac{\langle w_{2m}^\gamma \rangle_{[0,1)}^{1/\gamma}}{\langle w_{2m} \rangle_{[0,1)}}=+\infty.
\end{equation}
A simple dyadic translation and dilation argument which involves ``pasting" dilated copies of the measure $\mu_{2m}$ and weight $w_{2m}$ in the blocks $[2^{m},2^{m+1}), \, m \geq 1 $ and scaling both by multiplication by $2^m$ then furnishes a single measure $\mu$ and weight $w$ satisfying the conclusions. On $[1,2)$ and the left-half line, we take $\mu$ to be the Lebesgue measure and $w$ the constant density $1$. We leave the verification of this construction to the interested reader.

In particular, setting $I_k=[0, 2^{-k})$ and $I_k^{s}=[2^{-k},2^{-k+1})$ for $k \geq 1$, $\mu_n$ is defined to be uniform on each $I_k^s$ inductively via $\mu_n(I_1)=\mu_n(I_1^s)=1/2$ and the equations
\begin{equation}
\mu_n(I_{k})= (1-b_k) \mu_n(I_{k-1}), \quad \mu_n(I_{k}^s)= b_k\, \mu_n(I_{k-1}), 
\end{equation}
\begin{equation}
b_k= \begin{cases}
\frac{1}{k^2}, \, 2 \leq k \leq n\\
\frac{1}{n^2}, \, n<k.
\end{cases}    
\end{equation}
Verifying the balance condition on each $\mu_n$ and uniformity of the balance constants in $n$ is routine. The reader is encouraged to consult \cite[Theorem~3.7]{BCAPW25} for additional details.

Define the weight $w_n$ by the density 
\begin{equation}
w_n(x)= \begin{cases}
\dfrac{k}{(\log(ek))^2}, \, x \in I_k^s, \, 1 \leq k \leq n/2\\
\dfrac{n-k+1}{(\log(e(n-k+1)))^2}, \, x \in I_k^s, \, n/2 < k \leq n\\
1, \, x \in I_k^s, \, k>n
\end{cases}.
\end{equation}
One can check $w_n \in A_2$. Indeed, the key average to check is $\langle w_n \rangle_{I_k}$ for $1 \leq k \leq n$, and 
\begin{align*}
\langle w_n \rangle_{I_k}  \sim   \int_{I_k}w_n\, d\mu_n \sim & \sum_{j=k+1}^{n}w_n(I_j^s)+ \sum_{j=n+1}^\infty\mu_n(I_j^s)\\
& \sim \sum_{j=k+1}^{n/2}\dfrac{ 1}{j(\log{(ej)})^2} + \sum_{j= \max \{k+1, n/2+1\}}^n\frac{(n-j+1)}{j^2(\log(e(n-j+1)))^2} + \mu_n(I_n) \\
& \lesssim \sum_{j=2}^{\infty}\dfrac{ 1}{j(\log{(ej)})^2} +1,
\end{align*}
which is finite by the integral test. The same computation also shows $\int_{I_k} w_n^{\gamma}\, d \mu_n$ can be made arbitrarily large for fixed small $k$ large $n$, as the corresponding partial sums  $$\sum_{j=k+1}^{n/2}\dfrac{ 1}{j^{2-\gamma}(\log{(ej)})^{2 \gamma}}$$  diverge as $n \rightarrow \infty$. On the other hand, one can also readily verify the appropriate interval configurations to get $w_n \in A_2^{b}$. The key is that a potentially large average such as $\langle w_n\rangle_{I_k^s}$ is always compensated for, either by the average $\langle w_n^{-1} \rangle_J$ on a neighboring dyadic $J$, or by a normalization factor such as $\dfrac{m(I_{k+1})}{\mu(I_{k+1})}.$ 
 
\end{proof}

At the same time, the existence of a dyadic reverse H\"{o}lder inequality is not enough to guarantee a weight belongs to $\widehat{A}_2$.

\begin{example}
There exists a balanced measure $\mu$ and weight $w$ such that $w \in A_2^{b} \, \setminus \, \widehat{A}_2$ and there is $\gamma>1$ such that $w$ satisfies \begin{equation}
\sup_{I \in \D} \dfrac{\langle w^\gamma \rangle_{I}^{1/\gamma}}{\langle w \rangle_{I}}<+\infty.
\end{equation}
\end{example}
\begin{proof}
Use the exact reciprocal, $w^{-1}$, of the weight example $w$ provided in \cite[Theorem~3.7]{BCAPW25} with any $1<\gamma<2$.
\end{proof}

The following proposition gives a clean characterization of $\widehat{A}_p$ weights.
\begin{proposition}\label{HatComparability}
Let $1 < p<\infty$, $\nu \in \widehat{A}_p$ and $I \in \D$. Then
\begin{equation}\dfrac{1}{[\nu]_{\widehat{A}_p}} \, \ang{\nu}_I \leq  \ang{\nu}_{\widehat{I}} \leq [\nu]_{\widehat{A}_p}  \ang{\nu}_I. 
\label{eq:HatComparability}\end{equation}
Conversely, if $\nu \in A_p$ and there exists $C>0$ such that $\nu$ satisfies \eqref{eq:HatComparability} with constant $C$ for all $I \in \D$, then $\nu \in \widehat{A}_p$ with 
$$[\nu]_{\widehat{A}_p} \leq C\, [\nu]_{A_p}.$$
\end{proposition}
\begin{proof}
First assume $\nu \in \widehat{A}_p.$ For the upper estimate, note that by the definition of $\widehat{A}_p$ and H\"{o}lder's inequality,
$$\dfrac{\nu(\widehat{I})}{\mu(\widehat{I})} \leq [\nu]_{\widehat{A}_p} \, \left(\dfrac{\mu(I)}{\nu^{1-p'}(I)}\right)^{p-1} \leq [\nu]_{\widehat{A}_p} \, \dfrac{\nu(I)}{\mu(I)}.  $$
The lower estimate is proved in a similar manner. Next, assume $\nu \in A_p$ and there exists $C>0$ so \eqref{eq:HatComparability} is satisfied. We get, for any $I \in \D$
$$ \langle \nu \rangle_{\widehat{I}} \,\langle \nu^{1-p'} \rangle_I^{p-1} \leq C \langle \nu \rangle_I \langle \nu^{1-p'} \rangle_I^{p-1} \leq C \, [\nu]_{A_p},  $$
while
\begin{align*}
\langle \nu \rangle_I \,\langle \nu^{1-p'} \rangle_{\widehat{I}}^{p-1} & \leq C\, \langle \nu \rangle_{\widehat{I}} \langle \nu^{1-p'} \rangle_{\widehat{I}}^{p-1}\  \leq C [\nu]_{A_p}.
\end{align*}
\end{proof}

\section{Weighted \texorpdfstring{$\BMO$}{BMO} spaces}\label{sec:weighted-bmo}
We use the distinction between parent-centered $\BMO$ and self-centered
$\bmo$, which is standard in the nonhomogeneous setting. For the unweighted discussion, see \cite{DLWW}.
\begin{definition}
\label{def:sec3-bmo}
For a weight $\nu$ and $1\leq q<\infty$, define
\begin{align*}
 \|b\|_{\BMO_{\nu,q}}
 &=\sup_{I\in\mathcal D}
  \left(\frac1{\nu(I)}\int_I|b-b_{\widehat I}|^q\nu^{1-q}\,d\mu\right)^{1/q},\\
 \|b\|_{\bmo_{\nu,q}}
 &=\sup_{I\in\mathcal D}
  \left(\frac1{\nu(I)}\int_I|b-b_I|^q\nu^{1-q}\,d\mu\right)^{1/q}.
\end{align*}
For weights $\sigma,\lambda$ and $1\leq p<\infty$, define
\begin{align*}
 \|b\|_{\BMO_p(\sigma,\lambda)}
 &=\sup_{I\in\mathcal D}
  \left(\frac1{\sigma(I)}\int_I|b-b_{\widehat I}|^p\lambda\,d\mu\right)^{1/p},\\
 \|b\|_{\bmo_p(\sigma,\lambda)}
 &=\sup_{I\in\mathcal D}
  \left(\frac1{\sigma(I)}\int_I|b-b_I|^p\lambda\,d\mu\right)^{1/p}.
\end{align*}
For simplicity, we write $\BMO_\nu=\BMO_{\nu,1}$, $\bmo_\nu=\bmo_{\nu,1}$, and we denote
\[
 J_\nu(b)=\sup_{I\in\mathcal D}
       \frac{|b_I-b_{\widehat I}|}{\langle\nu\rangle_I}.
\]
\end{definition}
Standard applications of triangle inequality and Hölder's inequality show that for every $q>1$,
\[
 \|b\|_{\BMO_\nu}\leq\|b\|_{\BMO_{\nu,q}},\qquad
 \|b\|_{\bmo_\nu}\leq\|b\|_{\bmo_{\nu,q}},
, \qquad \|b\|_{\BMO_\nu} \sim \|b\|_{\bmo_\nu} + J_\nu(b).\]

The following lemma is
in the spirit of the median decomposition in
\cite[Theorem~1.3]{Hanninen17}, and adapts the oscillation lemma of
\cite[Lemma~5.1]{LORR2017} to our setting.

\begin{lemma}[Oscillation Lemma]\label{lem:OscLemma}
Let $b\in L^1_{\mathrm{loc}}(\mu)$ and $I_0\in\D$. Suppose
$\mathcal S\subseteq\D(I_0)$ contains $I_0$ and has Carleson packing
constant at most $\Lambda$. Then there is a collection
$\mathcal S\subseteq\mathcal C\subseteq\D(I_0)$ with Carleson packing
constant at most $\frac43(\Lambda+1)$ such that for every $I\in\mathcal C$,
\[
 |b-b_{\widehat I}|\1_I
 \le 4\sum_{J\in\mathcal C\cap\D(I)}
       \langle |b-b_{\widehat J}|\rangle_J\,\1_J
 \qquad \mu\text{-a.e.}
\]
\end{lemma}

\begin{proof}
For $I\in\D(I_0)$, set $A_I=\langle |b-b_{\widehat I}|\rangle_I$.
Let $\mathcal C(I)$ consist of the maximal dyadic intervals
$J\subsetneq I$ for which
\[
 \langle |b-b_{\widehat I}|\rangle_J>4A_I
 \qquad\text{or}\qquad J\in\mathcal S.
\]
By maximality, the intervals in $\mathcal C(I)$ are disjoint and 
\[
 \sum_{J\in\mathcal C(I)\setminus\mathcal S}\mu(J)
 \le \frac14\mu(I).
\]

Starting from $\mathcal C_0=\{I_0\}$, set
\[
 \mathcal C_{n+1}=\bigcup_{I\in\mathcal C_n}\mathcal C(I),
 \qquad \mathcal C=\bigcup_{n\ge0}\mathcal C_n.
\]
By construction, we have $\mathcal S\subseteq\mathcal C$. We now verify the
Carleson condition for $\mathcal C$. For $K\in\D(I_0)$ set
\[
 \mathcal C^{(n)}=\bigcup_{j=0}^n\mathcal C_j,
 \qquad
 T_n(K)=\sum_{J\in\mathcal C^{(n)}\cap\D(K)}\mu(J).
\]
Denote by $\mathcal M_n(K)$ the maximal intervals in
$\mathcal C^{(n)}\cap\D(K)$.
Every nonmaximal interval in
$\mathcal C^{(n)}\cap\D(K)$ belongs to $\mathcal C(I)$ for a unique
$I\in\mathcal C^{(n-1)}\cap\D(K)$. Thus, distinguishing between
the intervals belonging to $\mathcal S$ and those selected by the
oscillation condition, we obtain
\begin{align*}
 T_n(K)
 &\le \sum_{J\in\mathcal M_n(K)}\mu(J)
    +\sum_{J\in\mathcal S\cap\D(K)}\mu(J)
    +\sum_{I\in\mathcal C^{(n-1)}\cap\D(K)}
       \sum_{J\in\mathcal C(I)\setminus\mathcal S}\mu(J)\\
 &\le (1+\Lambda)\mu(K)+\frac14 T_{n-1}(K)\\
 &\le (1+\Lambda)\mu(K)+\frac14 T_n(K).
\end{align*}
Absorbing the last term and letting $n\to\infty$ yields
\[
 \sum_{J\in\mathcal C\cap\D(K)}\mu(J)
 \le \frac43(1+\Lambda)\mu(K).
\]

Finally, for $I\in\mathcal C$, the stopping condition guarantees that
\[
 |b-b_{\widehat I}|\le 4A_I
 \qquad\mu\text{-a.e. on }
 I\setminus\bigcup_{J\in\mathcal C(I)}J.
\]
On the other hand, for every $J\in\mathcal C(I)$, maximality gives
\[
 |b_{\widehat J}-b_{\widehat I}|
 \le \langle|b-b_{\widehat I}|\rangle_{\widehat J}
 \le 4A_I.
\]
Consequently,
\[
 |b-b_{\widehat I}|\1_I
 \le 4A_I\1_I+
 \sum_{J\in\mathcal C(I)}|b-b_{\widehat J}|\1_J.
\]
Iterating the previous inequality
proves the claim.
\end{proof}
\begin{remark}
 For $\mathcal S=\{I\}$, the construction
produces a $3/4$-sparse family $\mathcal C_I$. Since
$|b_I-b_{\widehat I}|\le\langle|b-b_{\widehat I}|\rangle_I$ and
$I\in\mathcal C_I$, we get the key bound
\begin{equation}\label{eq:sec3-singleton-oscillation}
 \bigl(|b-b_{\widehat I}|+|b-b_I|\bigr)\1_I
 \lesssim \|b\|_{\BMO_\nu}\mathcal A_{\mathcal C_I}(\nu\1_I).
\end{equation}
   
\end{remark}

The oscillation lemma yields a novel, nonhomogeneous weighted John-Nirenberg inequality for $\BMO_\nu$ and the two-weight oscillation estimates below. For the corresponding self-centered weighted BMO estimates in the Lebesgue setting, see \cite[Theorem~4.1 and Proposition~4.3]{HLW17}.

\begin{theorem}
\label{thm:sec3-intrinsic-jn}
Let $1<q<\infty$. If $\nu^{1-q}\in A_q(\mu)$, equivalently
$\nu\in A_{q'}(\mu)$, then
\[
 \|b\|_{\BMO_\nu}\leq\|b\|_{\BMO_{\nu,q}}
       \leq C(q,[\nu]_{A_{q'}})\|b\|_{\BMO_\nu},
 \qquad
 \|b\|_{\bmo_{\nu,q}}
       \leq C(q,[\nu]_{A_{q'}})\|b\|_{\BMO_\nu}.
\]
If $\nu\in A_r(\mu)$, $1<r<\infty$, these estimates hold for every
$1<q\leq r'$. In this case, for $N=\|b\|_{\BMO_\nu}<\infty$, every
$I\in\D$ and every $t>0$ satisfy
\[
 \nu\bigl(\{x\in I:\nu(x)^{-1}|b(x)-b_{\widehat I}|>t\}\bigr)
 \leq C\min\{1,(N/t)^{r'}\}\nu(I).
\]
\end{theorem}
\begin{proof}
For $c=b_I$ or $c=b_{\widehat I}$, apply the weighted sparse bound to
\eqref{eq:sec3-singleton-oscillation}:
\[
 \|(b-c)\1_I\|_{L^q(\nu^{1-q}\,d\mu)}
 \lesssim\|b\|_{\BMO_\nu}\|\nu\1_I\|_{L^q(\nu^{1-q}\,d\mu)}
 =\|b\|_{\BMO_\nu}\nu(I)^{1/q}.
\]
This gives both upper moment estimates. The lower bound for the
$\BMO_\nu$ norms follows from H\"older's inequality.
If $q\leq r'$, then $q'\geq r$ and, by Jensen's inequality, we have
$[\nu]_{A_{q'}}\leq[\nu]_{A_r}$. At the endpoint $q=r'$ we have
\[
 \int_I\left(\frac{|b-b_{\widehat I}|}{\nu}\right)^{r'}\nu\,d\mu
       \leq C N^{r'}\nu(I).
\]
The distribution estimate now follows from Chebyshev's inequality.
\end{proof}

We now clarify the relations between two-weighted $\BMO$ spaces and Bloom $\BMO$ spaces in the nonhomogeneous dyadic setting.
\begin{theorem}
\label{thm:sec3-ordered-jn}
Let $1<p<\infty$, $\sigma,\lambda\in A_p(\mu)$, and
$\nu=(\sigma/\lambda)^{1/p}$. Then
\[
 \|b\|_{\BMO_p(\sigma,\lambda)}\simeq\|b\|_{\BMO_\nu},
 \qquad
 \|b\|_{\bmo_\nu}
 \lesssim\|b\|_{\bmo_p(\sigma,\lambda)}
 \lesssim\|b\|_{\BMO_\nu}.
\]
The comparison constants depend only on $p$, $[\sigma]_{A_p}$, and
$[\lambda]_{A_p}$.
\end{theorem}
\begin{proof}
The weighted sparse bound on $L^p(\lambda\,d\mu)$ applied to
\eqref{eq:sec3-singleton-oscillation} gives both upper bounds, since
$\|\nu\1_I\|_{L^p(\lambda\,d\mu)}=\sigma(I)^{1/p}$.
For the lower bounds, put $v=\lambda^{1-p'}$.
By H\"older and the $A_p$ inequalities, we have
\[
 \langle\sigma\rangle_I^{1/p}\langle v\rangle_I^{1/p'}
 \langle\nu^{-1}\rangle_I
 \le([\sigma]_{A_p}[\lambda]_{A_p})^{1/p}.
\]
Since $\langle\nu\rangle_I\langle\nu^{-1}\rangle_I\ge1$, we obtain
\begin{equation}\label{eq:sec3-bloom-average}
 \sigma(I)^{1/p}v(I)^{1/p'}
 \le([\sigma]_{A_p}[\lambda]_{A_p})^{1/p}\nu(I).
\end{equation}
For either $c=b_I$ or $c=b_{\widehat I}$, weighted H\"older then yields
\[
 \frac1{\nu(I)}\int_I|b-c|\,d\mu
 \lesssim\left(\frac1{\sigma(I)}\int_I|b-c|^p\lambda\,d\mu\right)^{1/p}.
\]
\end{proof}
The goal of the next results is to understand for which pair of weights the previous equivalence holds also for $\bmo$ spaces. Recall first the following useful fact.
\begin{lemma}[{\cite[Proposition~1.4]{Hanninen18}}]
\label{lem:local-carleson}
Let $w$ be a weight and $J\in\D$. If $a_I\ge0$ and
$$\sum_{I\subseteq K}a_I\le A w(K), \quad \text{ for all dyadic $K \subseteq J $}$$ then
for nonnegative numbers $t_I$
\begin{equation}\label{eq:local-carleson}
 \sum_{I\subseteq J}t_Ia_I
 \le A\int_J\sup_{I\subseteq J}(t_I\1_I)\,w\,d\mu .
\end{equation}
\end{lemma}
The next proposition is crucial to pass from two weight $\bmo$ norms to Bloom $\bmo$ norms. Since it involves packing estimates, we refer to it as a Carleson transfer result.
\begin{proposition}[Carleson transfer]\label{prop:carleson-transfer}
Let $1<p<\infty$, $\sigma,\lambda\in A_p(\mu)$, and
$\nu=(\sigma/\lambda)^{1/p}$. For every nonnegative sequence $(a_I)$,
\begin{equation}\label{eq:carleson-transfer-density}
 \sup_{J\in\D}\frac1{\nu(J)}\sum_{I\subseteq J}a_I
 \simeq
 \sup_{J\in\D}\frac1{\sigma(J)}
       \sum_{I\subseteq J}\frac{\sigma(I)}{\nu(I)}a_I ,
\end{equation}
with constants depending only on $p$, $[\sigma]_{A_p}$, and $[\lambda]_{A_p}$.
\end{proposition}
\begin{proof}
Denote the two suprema by $C_\nu$ and $C_\sigma$, respectively, and put
$v=\lambda^{1-p'}$ and $r_I=\sigma(I)/\nu(I)$. By
\eqref{eq:sec3-bloom-average}, we have $$r_I\lesssim(\nu(I)/v(I))^{p-1} \lesssim (M_{\D,v}f_J(x))^{p-1} \mathbf{1}_J(x) , \qquad \text{ $\mu$-almost every $x \in I$, $I \subset J$.}$$ 
For fixed $J$, put $f_J=(\nu/v)\1_J$, so $\nu(I)/v(I)$ is its
$v$-average on $I\subseteq J$. Lemma~\ref{lem:local-carleson} applied
with $w=\nu$ and $t_I=r_I$ gives
\begin{align*}
 \sum_{I\subseteq J}r_Ia_I
 &\le C_\nu\int_J\sup_{I\subseteq J}(r_I\1_I)\,\nu\,d\mu\\
 &\lesssim C_\nu\int_J (M_{\D,v}f_J)^{p-1}f_Jv\,d\mu
 \lesssim C_\nu\|f_J\|_{L^p(v)}^p=C_\nu\sigma(J).
\end{align*}

For the reverse bound, apply the lemma to $(r_Ia_I)$ in place of $(a_I)$ with $w=\sigma$
and $t_I=r_I^{-1}$. Now $r_I^{-1}$ is the $\sigma$-average of
$g_J=(\nu/\sigma)\1_J$ on $I\subseteq J$, so
\begin{align*}
 \sum_{I\subseteq J}a_I
 &\le C_\sigma\int_J\sup_{I\subseteq J}(r_I^{-1}\1_I)\,\sigma\,d\mu\\
 &\le C_\sigma\int_J M_{\D,\sigma}g_J\,\sigma\,d\mu\\
 &\lesssim C_\sigma\,\sigma(J)^{1/p}\|g_J\|_{L^{p'}(\sigma)}
 =C_\sigma\,\sigma(J)^{1/p}v(J)^{1/p'}
 \lesssim C_\sigma\nu(J).
\end{align*}
Here we again used
\eqref{eq:sec3-bloom-average}. Taking suprema proves the comparison.
\end{proof}

\begin{theorem}
\label{sec3:intrinsic-equivalence}
Let $1<p<\infty$, $\sigma,\lambda\in\widehat A_p(\mu)$, and
$\nu=(\sigma/\lambda)^{1/p}$. The equivalence
\[
 \|b\|_{\bmo_p(\sigma,\lambda)}\simeq \|b\|_{\bmo_{\nu,p}}
\]
holds if and only if
$\nu\in A_{p'}(\mu)$. The constants depend only on $p$,
$[\sigma]_{\widehat A_p}$, $[\lambda]_{\widehat A_p}$, and $[\nu]_{A_{p'}}$.
\end{theorem}

\begin{proof}
Suppose first that $\nu\in A_{p'}$ and put $w=\nu^{1-p}\in A_p$.
Fix $I_0\in\D$. We first estimate the oscillation of $b$ about $b_{I_0}$
in both $L^p(\lambda)$ and $L^p(w)$ using the same sparse family.
Since Lemma~\ref{lem:OscLemma} controls $|b-b_{\widehat I}|$ on $I$,
we apply it to each child $I$ of $I_0$ with $\mathcal S=\{I\}$.
In both cases $b_{\widehat I}=b_{I_0}$. Denoting by $\mathcal C_*$
the union of the two families and setting
$A_J=\langle|b-b_{\widehat J}|\rangle_J$, we obtain
\[
 |b-b_{I_0}|\1_{I_0}
 \le 4\sum_{J\in\mathcal C_*}A_J\1_J
 \lesssim \mathcal A_{\mathcal C_*}
       \bigg(\sum_{J\in\mathcal C_*}A_J\1_{E_J}\bigg),
\]
where in the last inequality we used that $\mathcal C_*$ is
$3/4$-sparse, so the pairwise disjoint sets $E_J\subseteq J$
satisfy $\langle\1_{E_J}\rangle_J\ge 3/4$. For $\omega\in\{w,\lambda\}$ and $I\in\D$, set
\[
 a_I(\omega)=
 \sum_{J\in\{I_-,I_+\}\cap\mathcal C_*}A_J^p\omega(J).
\]
Since every $J\in\mathcal C_*$ is strictly contained in $I_0$,
the weighted sparse bound gives
\[
 \int_{I_0}|b-b_{I_0}|^p\omega\,d\mu
 \lesssim\sum_{J\in\mathcal C_*}A_J^p\omega(J)
 =\sum_{I\subseteq I_0}a_I(\omega).
\]
On the other hand, if $J\subsetneq K$, then $\widehat J\subseteq K$,
so $A_J\le 2M_{\D}((b-b_K)\1_K)$ on $J$. Since
$\omega(J)\lesssim\omega(E_J)$, we get for every $K\in\D$
\begin{align*}
 \sum_{I\subseteq K}a_I(\omega)
 &=\sum_{\substack{J\in\mathcal C_*\\J\subsetneq K}}
       A_J^p\omega(J)\\
 &\lesssim
 \sum_{\substack{J\in\mathcal C_*\\J\subsetneq K}}
       \int_{E_J}\bigl(M_{\D}((b-b_K)\1_K)\bigr)^p\omega\,d\mu\\
 &\lesssim\int_K|b-b_K|^p\omega\,d\mu.
\end{align*}

By \eqref{eq:sec3-bloom-average}, H\"older's inequality and
$\lambda\in A_p$, we have $\langle\nu\rangle_J^p\simeq
\langle\sigma\rangle_J/\langle\lambda\rangle_J$.
Moreover, $\nu\in A_{p'}$ gives
$\langle w\rangle_J\simeq\langle\nu\rangle_J^{1-p}$. Thus
\[
 \frac{\lambda(J)}{w(J)}
 \simeq\frac{\sigma(J)}{\nu(J)}
 \simeq\frac{\sigma(I)}{\nu(I)}
 \qquad J\in\{I_-,I_+\}.
\]
The last comparison follows from Proposition~\ref{HatComparability}
since $\sigma\in\widehat A_p$ and, by Proposition~\ref{NuInA2Hat},
$\nu\in\widehat A_2$.
Hence $a_I(\lambda)\simeq[\sigma(I)/\nu(I)]a_I(w)$.
Applying Proposition~\ref{prop:carleson-transfer} to $(a_I(w))$ yields
\[
 \sup_K\frac1{\sigma(K)}\sum_{I\subseteq K}a_I(\lambda)
 \simeq
 \sup_K\frac1{\nu(K)}\sum_{I\subseteq K}a_I(w).
\]
Taking $K=I_0$ on either side and using the maximal function estimate
on the other, we obtain
\[
 \begin{aligned}
 \|(b-b_{I_0})\1_{I_0}\|_{L^p(\lambda)}
 &\lesssim\|b\|_{\bmo_{\nu,p}}\sigma(I_0)^{1/p},\\
 \|(b-b_{I_0})\1_{I_0}\|_{L^p(w)}
 &\lesssim\|b\|_{\bmo_p(\sigma,\lambda)}\nu(I_0)^{1/p}.
 \end{aligned}
\]
Taking the supremum over $I_0$ proves sufficiency.

For necessity, take $b=\nu$. The $A_p$ condition for $\lambda$ yields
\[
 \nu_I\,\lambda(I)^{1/p}
 \le \sigma(I)^{1/p}
     \langle\lambda\rangle_I^{1/p}
     \langle\lambda^{1-p'}\rangle_I^{1/p'}
 \le [\lambda]_{A_p}^{1/p}\sigma(I)^{1/p}.
\]
Since $\nu^p\lambda=\sigma$, it follows that
$\|\nu\|_{\bmo_p(\sigma,\lambda)}<\infty$. The asserted
equivalence implies $N:=\|\nu\|_{\bmo_{\nu,p}}<\infty$, and
\[
 \nu_I\left(\int_I\nu^{1-p}\,d\mu\right)^{1/p}
 \le
 \left(\int_I|\nu-\nu_I|^p\nu^{1-p}\,d\mu\right)^{1/p}
 +\nu(I)^{1/p}
 \le(N+1)\nu(I)^{1/p}.
\]
Thus $\nu_I^{p-1}\langle\nu^{1-p}\rangle_I\le(N+1)^p$,
which is the $A_{p'}$ condition.
\end{proof}

\begin{remark}
Since $\nu\in\widehat A_2\subseteq A_2$, the condition $\nu\in A_{p'}$
is automatic for $1<p\le2$. In particular, at $p=2$ the dual pair
$(\lambda^{-1},\sigma^{-1})$ also lies in $\widehat A_2$ and has the
same Bloom weight, so
\[
 \|b\|_{\bmo_2(\sigma,\lambda)}\simeq\|b\|_{\bmo_{\nu,2}}
 \simeq\|b\|_{\bmo_2(\lambda^{-1},\sigma^{-1})}.
\]
At general $p$ the space $\bmo_{p'(\lambda^{1-p'}, \sigma^{1-p'})}$ corresponding to the dual pair
$(\lambda^{1-p'},\sigma^{1-p'})$ is defined using $L^{p'}$ averages and
requires $\nu\in A_p$ for Bloom equivalence.

For $p>2$, the condition $\nu\in A_{p'}$ can fail even for $\mu$ equal to the Lebesgue
measure. Take $\sigma(x)=|x|^{p-1-\varepsilon}$ and
$\lambda(x)=|x|^{-1+\varepsilon}$ with $\varepsilon>0$ sufficiently small.
Both weights lie in $A_p(dx)=\widehat A_p(dx)$, whereas
$\nu^{1-p}(x)=|x|^{-(p-1)(1-2\varepsilon/p)}$ is not locally integrable
at the origin.
\end{remark}
In the Appendix, we provide an example showing that two-weighted and one weight Bloom BMO are not necessarily equivalent in the self-centered case under $A_2$ weight assumptions. This should be contrasted with the parent-centered equivalence result in Theorem \ref{thm:sec3-ordered-jn}, which merely requires $A_2.$
See Proposition~\ref{prop:sec3-ordinary-a2-failure} in the Appendix.
\section{Two-weight bounds and commutators}\label{sec:two-weight}
Throughout this section, let $b\in L^1_{\mathrm{loc}}(\mu)$.
Fix $1<p<\infty$ and
$\sigma,\lambda\in A_p(\mu)$, and set
\[
 u=\sigma^{1-p'},\qquad v=\lambda^{1-p'},\qquad
 \nu=(\sigma/\lambda)^{1/p}.
\]
Unless indicated otherwise, comparison constants depend only on the
exponents and weight characteristics. Our goal is to prove
Theorem~\ref{intro:commutator}. Following \cite[Theorem~4.7]{DLWW},
we use the paraproduct decomposition of the commutator. We first
study two-weight bounds for the paraproduct and its adjoint, and then
for $\Hilb$.

\subsection{Paraproducts}
Recall that the paraproduct with symbol $b$ and its adjoint are defined as
\begin{align*}
 \Pi_b f&=\sum_{I\in\D}(\mathbb E_I f)\Delta_I b,\\
 \Pi_b^\ast f&=\sum_{I\in\D}\mathbb E_I(b\,\Delta_I f)
              =\sum_{I\in\D}\mathbb E_I(\Delta_I b\,\Delta_I f).
\end{align*}
We denote $\Pi_b^{\mathcal E}$ and $\Pi_b^{\ast,\mathcal E}$ when restricting the sums to a subset $\mathcal E\subset\D$. The $L^p$ boundedness of these operators can depend on $p$ even in
the unweighted setting, see \cite[Theorem~4.8 and Remark~4.9]{Tre13}.
For the general two-measure testing conditions see
\cite[Theorems~1.8 and~1.9]{LT18}. We show that when
$\sigma,\lambda\in A_p$, the boundedness of $\Pi_b$ from $L^p(\sigma)$
to $L^p(\lambda)$ is equivalent to $b\in\bmo_p(\sigma,\lambda)$.

\begin{theorem}\label{s4p:quadratic}
Let $1<p<\infty$, $\sigma,\lambda\in A_p(\mu)$, and
$b\in L^1_{\mathrm{loc}}(\mu)$. Then
\[
 \begin{aligned}
 \|\Pi_b:L^p(\sigma)\to L^p(\lambda)\|
 &\simeq \|b\|_{\bmo_p(\sigma,\lambda)},\\
 \|\Pi_b^\ast:L^p(\sigma)\to L^p(\lambda)\|
 &\simeq \|b\|_{\bmo_{p'}(v,u)}.
 \end{aligned}
\]
The constants depend
only on $p$, $[\sigma]_{A_p}$, and $[\lambda]_{A_p}$.
\end{theorem}

\begin{proof} We only prove the first statement, since the second follows from duality.
Suppose that $\Pi_b:L^p(\sigma)\to L^p(\lambda)$ is bounded.
Fix $J\in\D$ and put $f=\Pi_b\1_J$, so that
\[
 (b-b_J)\1_J=(f-\ang{f}_J)\1_J=f \1_J- \mathbb{E}_Jf.
\]
Moreover,
\[
 \|\mathbb E_Jf\|_{L^p(\lambda)}
 \le
 \frac{\lambda(J)^{1/p}v(J)^{1/p'}}{\mu(J)}
 \|f\1_J\|_{L^p(\lambda)}
 \le [\lambda]_{A_p}^{1/p}\|f\1_J\|_{L^p(\lambda)}.
\]
Consequently,
\[
 \|(b-b_J)\1_J\|_{L^p(\lambda)}
 \le \bigl(1+[\lambda]_{A_p}^{1/p}\bigr)
       \|\Pi_b:L^p(\sigma)\to L^p(\lambda)\|\,\sigma(J)^{1/p}.
\]
Taking the supremum over $J$ proves necessity.

For sufficiency, we use the stopping argument in \cite{LT18}.
Write $\mathsf B=\|b\|_{\bmo_p(\sigma,\lambda)}<\infty$ and fix a
finite collection $\mathcal E\subset\D$ and $f\in L^p(\sigma)$.
Starting from the maximal intervals of $\mathcal E$, select for each
stopping interval $I$ the maximal $J\in\mathcal E$, $J\subsetneq I$,
satisfying
\[
 \langle|f|\rangle_J>2\langle|f|\rangle_I.
\]
The resulting family $\mathcal F$ is $1/2$-sparse. For $I\in\mathcal F$,
denote by $\mathcal F(I)$ its stopping children and put
\[
 E_I=I\setminus\bigcup_{J\in\mathcal F(I)}J.
\]

For $J\in\mathcal E$, let $\pi(J)$ be the smallest interval in
$\mathcal F$ containing $J$. We decompose
\[
 \Pi_b^{\mathcal E}f=\sum_{I\in\mathcal F}B_I,
 \qquad
 B_I=\sum_{\substack{J\in\mathcal E\\\pi(J)=I}}
           \langle f\rangle_J\Delta_J b.
\]
By construction, $B_I$ is a martingale multiplier of $(b-b_I)\1_I$
with coefficients bounded by $2\langle|f|\rangle_I$. Hence
\[
 \|B_I\|_{L^p(\lambda)}
 \lesssim \langle|f|\rangle_I
             \|(b-b_I)\1_I\|_{L^p(\lambda)}
 \le \mathsf B\,\langle|f|\rangle_I\,\sigma(I)^{1/p}.
\]

Moreover, $B_I$ is constant on every $J\in\mathcal F(I)$.
Thus, given $0\le g\in L^{p'}(\lambda)$, setting
\[
 g^I=g\1_{E_I}
     +\sum_{J\in\mathcal F(I)}
       \left(\frac1{\lambda(J)}\int_J g\lambda\,d\mu\right)\1_J,
\]
we have $\int_I|B_I|g\lambda\,d\mu=\int_I|B_I|g^I\lambda\,d\mu$.
By two applications of H\"older's inequality and the preceding
estimate,
\begin{align*}
 \int |\Pi_b^{\mathcal E}f|g\lambda\,d\mu
 &\le \sum_{I\in\mathcal F}\int_I|B_I|g^I\lambda\,d\mu\\
 &\lesssim \mathsf B
 \left(\sum_{I\in\mathcal F}
       \langle|f|\rangle_I^p\sigma(I)\right)^{1/p}
 \left(\sum_{I\in\mathcal F}
       \|g^I\|_{L^{p'}(\lambda)}^{p'}\right)^{1/p'}.
\end{align*}
Since $w(I)\lesssim w(E_I)$ for $w\in A_p$, the disjointness of
the $E_I$ and the maximal inequalities give
\begin{align*}
 \sum_{I\in\mathcal F}\langle|f|\rangle_I^p\sigma(I)
 &\lesssim \|M_{\D}f\|_{L^p(\sigma)}^p
 \lesssim \|f\|_{L^p(\sigma)}^p,\\
 \sum_{I\in\mathcal F}\|g^I\|_{L^{p'}(\lambda)}^{p'}
 &\lesssim \|M_{\D,\lambda}g\|_{L^{p'}(\lambda)}^{p'}
 \lesssim \|g\|_{L^{p'}(\lambda)}^{p'}.
\end{align*}
Consequently,
\[
 \|\Pi_b^{\mathcal E}f\|_{L^p(\lambda)}
 \lesssim \mathsf B\|f\|_{L^p(\sigma)}.
\]
The bound is uniform in $\mathcal E$, which proves the boundedness
of $\Pi_b$.
\end{proof}

\begin{corollary}Under the hypotheses in Theorem \ref{s4p:quadratic},
\label{s4p:parent-sufficient}
\[
\|b\|_{\bmo_p(\sigma, \lambda)}+\|b\|_{\bmo_{p'(v,u)}}\lesssim\|b\|_{\BMO_\nu}.
\]
Thus $b\in\BMO_\nu$ implies that both paraproducts map
$L^p(\sigma)$ boundedly into $L^p(\lambda)$.
\end{corollary}

\subsection{The dyadic Hilbert transform}
\label{s4h:section}

For the rest of this section, take $p\in (1,\infty)$, let $\mu$ be sibling balanced,
and assume $\sigma,\lambda\in A_p(\mu)$. Recall that by \eqref{DyadicHilbDef},
$\Hilb^2=-\mathrm{Id}$ and $\Hilb^*=-\Hilb$.

\begin{theorem}\label{s4h:p2}
The operator $\Hilb:L^p(\sigma)\to L^p(\lambda)$ satisfies
\begin{align}
 \|\Hilb:L^p(\sigma)\to L^p(\lambda)\|
 &\simeq\sup_{I\in\D}\frac{\|h_{I^s}\|_{L^p(\lambda)}}
                             {\|h_I\|_{L^p(\sigma)}}.
                                                       \label{s4h:haar-ratio}        
\end{align}
 The constants depend only on $p$, $[\sigma]_{A_p}$, $[\lambda]_{A_p}$ and the sibling balanced constant.

\end{theorem}
\begin{proof}
Set $v=\lambda^{1-p'}$. Let $f, g$ be finite linear combination of $\mu$-Haar functions. This class of functions is dense since $\{h_I\}_I$ is an unconditional basis on $L^p(\sigma d\mu)$ and $L^{p'}(v d\mu)$ for $\sigma, \lambda  \in A_p(\mu)$, see for example \cite{Lacey_2017}. Define $$M_\sigma: L^p(\sigma) \to L^p(\mu); \qquad M_\sigma(h_I)=d_I(\sigma)h_I, \quad d_I(\sigma)= \int h_I^2\sigma^{1/p} d\mu.$$
Then $M_\sigma$ is a bounded operator, since
\begin{align*}
    |\langle M_\sigma f,g\rangle| & \leq \sum_I |\ang{f,h_I} \ang{g,h_I}d_I(\sigma)| \\
    & \leq \int S_\mu f(x)S_\mu g(x) \sigma^{1/p}(x) d\mu \\ & \lesssim_{[\sigma]_{A_p}} \|f\|_{L^p(\sigma)}\|g\|_{L^{p'}(\mu)}.
\end{align*}
Using the fact that $d_I(\sigma)^{-1} \leq d_I(\sigma ^{-1})$ by a simple application of Cauchy-Schwarz, a similar argument shows that $M_\sigma^{-1}$, the multiplication operator with symbol $d_I(\sigma)^{-1}$ is also bounded from $L^p(\mu)$ to $L^p(\sigma)$, hence $M_\sigma$ is an isomorphism with inverse $M_\sigma^{-1}$. In particular, applying the two bounds to $h_I$ gives
\[
 d_I(w)\simeq\frac{\|h_I\|_{L^p(w)}}{\|h_I\|_{L^p(\mu)}}.
\] One can also verify that $M_\lambda^{-1}$ is a bounded operator from $L^{p'}(v)$ to $L^{p'}(\mu).$ Then we get that \begin{align*} \ang{\Hilb f, g}& =\sum_I  \ang{f,h_I}\ang{g,h_{I^s}} \text{sign}(I)  \\ & = \sum_I m_I \langle f, d_I(\sigma)h_I\rangle \ang{g, d_{I^s}(\lambda)^{-1}h_{I^s}}\text{sign}(I) \\ &= \langle \Hilb T_m M_\sigma f, M_\lambda^{-1} g \rangle,  \end{align*}
where $T_m$ is the Haar multiplier with symbol $$m_I=\frac{d_{I^s}(\lambda)}{d_I(\sigma)} \simeq \frac{\|h_{I^s}\|_{L^p(\lambda)}}{\|h_I\|_{L^p(\sigma)}}.$$
We conclude that \[ | \langle \Hilb f, g\rangle| \lesssim \sup_I |m_I| \|f\|_{L^p(\sigma)} \|g\|_{L^{p'}(v)}\lesssim \sup_I \frac{\|h_{I^s}\|_{L^p(\lambda)}}{\|h_I\|_{L^p(\sigma)}} \|f\|_{L^p(\sigma)} \|g\|_{L^{p'}(v)}.\]

This gives the upper bound in \eqref{s4h:haar-ratio}, and testing on
$h_I$ gives the reverse bound. \end{proof}
\begin{corollary}
 If $\sigma,\lambda\in\widehat A_p(\mu)$, we get 
 \begin{align}
 \|\Hilb:L^p(\sigma)\to L^p(\lambda)\| \simeq \sup_{I \in \mathcal{D}} \langle\nu\rangle_I^{-1}.
 \end{align}
\end{corollary}
\begin{proof}
 For $w\in\widehat A_p(\mu)$, Proposition~\ref{HatComparability} gives
$\langle w\rangle_K\simeq\langle w\rangle_I$ on each child $K$ of $I$.
Since $|h_I|$ is constant on each child, we obtain
\[
 \int_I |h_I|^p w\,d\mu
 =\sum_{K\in\mathrm{ch}(I)}\langle w\rangle_K\int_K |h_I|^p\,d\mu
 \simeq\langle w\rangle_I\|h_I\|_{L^p(\mu)}^p .
\]
Thus, if $\sigma,\lambda\in\widehat A_p(\mu)$,
$\nu=(\sigma/\lambda)^{1/p}$ and $\mu$ sibling balanced we get
\begin{equation}\label{s4h:hat-ratio}
 \frac{\|h_{I^s}\|_{L^p(\lambda)}}{\|h_I\|_{L^p(\sigma)}}
 \simeq
 \left(\frac{\langle\lambda\rangle_I}{\langle\sigma\rangle_I}\right)^{1/p}
 \simeq \langle\nu\rangle_I^{-1}.
\end{equation}
The last comparison follows from the Bloom-average bounds in the
proof of Theorem~\ref{sec3:intrinsic-equivalence}.    
\end{proof}

\subsection{The commutator}\label{s4c:section}

Let $1<p<\infty$ and assume that $\Hilb$ is bounded on both
$L^p(\sigma)$ and $L^p(\lambda)$. As above, we write
$u=\sigma^{1-p'}$, $v=\lambda^{1-p'}$, and
$\nu=(\sigma/\lambda)^{1/p}$. Recall the sibling difference 
\[
 \beta_I=\int_I b h_I^2\,d\mu-\int_{I^s} b h_{I^s}^2\,d\mu.
\]
When $\sigma=\lambda=1$, the following result recovers
\cite[Theorem~4.7]{DLWW}.

\begin{theorem}[Two-weight characterization]\label{s4c:characterization}
We have that
\begin{equation}\label{s4c:p2-norm}
\begin{aligned}
 \|[\Hilb,b]:L^p(\sigma)\to L^p(\lambda)\|
 \simeq \|b\|_{\bmo_p(\sigma,\lambda)}
       +\|b\|_{\bmo_{p'}(v,u)} +\sup_{I\in\D}|\beta_I|
       \frac{\|h_{I^s}\|_{L^p(\lambda)}}{\|h_I\|_{L^p(\sigma)}}.
\end{aligned}
\end{equation}
The constants depend only on $p$, the two $A_p$ characteristics, and
the one-weight bounds for $\Hilb$.
\end{theorem}
\begin{proof}Suppose that $N=\|[\Hilb,b]:L^p(\sigma)\to L^p(\lambda)\|<\infty$.
As in \cite[Proposition~2.1]{BCAPW25}, we test on indicators.
Since $\Hilb\1_I$ vanishes on $\widehat I$ and
$\Hilb((b-b_I)\1_I)$ is supported in $\widehat I$
\[
 \1_{\widehat I}[\Hilb,b]\1_I=\Hilb((b-b_I)\1_I).
\]
Using $\Hilb^2=-\mathrm{Id}$ and the boundedness of $\Hilb$ on
$L^p(\lambda)$, we obtain
\[
 \|(b-b_I)\1_I\|_{L^p(\lambda)}
 \lesssim \|[\Hilb,b]\1_I\|_{L^p(\lambda)}
 \le N\sigma(I)^{1/p}.
\]
Taking the supremum over $I$ and applying the same argument to the
adjoint  gives
\[
 \|b\|_{\bmo_p(\sigma,\lambda)}+\|b\|_{\bmo_{p'}(v,u)}\lesssim N.
\]
Finally, since $\Delta_{I^s}[\Hilb,b]h_I=\operatorname{sign}(I)\beta_I h_{I^s}$,
\[
 |\beta_I|\|h_{I^s}\|_{L^p(\lambda)}
 \lesssim \|[\Hilb,b]h_I\|_{L^p(\lambda)}
 \lesssim N\|h_I\|_{L^p(\sigma)}.
\]
Conversely, by the paraproduct decomposition,
\[
 [\Hilb,b]=[\Hilb,\Pi_b]+[\Hilb,\Pi_b^\ast]+\Hilb T_\beta,
 \qquad T_\beta h_I=\beta_I h_I.
\]
By Theorem~\ref{s4p:quadratic} and the one-weight bounds for $\Hilb$,
it remains to estimate $T_\beta$. With the notation of the proof of
Theorem~\ref{s4h:p2}, we have
\[
 T_\beta=M_\lambda^{-1}T_m M_\sigma,\qquad
 m_I=\beta_I\frac{d_I(\lambda)}{d_I(\sigma)}.
\]
Since $\Hilb$ is bounded on $L^p(\lambda)$ and $\Hilb h_{I^s}=\pm h_I$,
we conclude that
\begin{align*}
 \|T_\beta:L^p(\sigma)\to L^p(\lambda)\|
 &\lesssim \sup_{I\in\D}|m_I|
 \simeq \sup_{I\in\D}|\beta_I|
       \frac{\|h_I\|_{L^p(\lambda)}}{\|h_I\|_{L^p(\sigma)}} \lesssim \sup_{I\in\D}|\beta_I|
       \frac{\|h_{I^s}\|_{L^p(\lambda)}}{\|h_I\|_{L^p(\sigma)}}.
\end{align*}
\end{proof}

\begin{corollary}\label{s4c:hat}\label{s4c:parent-sufficient}
Let $\sigma,\lambda\in\widehat A_p(\mu)$ and $p^*=\max\{p,p'\}$. If
$\nu\in A_{(p^*)'}(\mu)$, then
\begin{equation}\label{s4c:intrinsic-norm}
 \|[\Hilb,b]:L^p(\sigma)\to L^p(\lambda)\|
 \simeq \|b\|_{\bmo_{\nu,p^*}}
       +\sup_{I\in\D}\frac{|\beta_I|}{\langle\nu\rangle_I}.
\end{equation}
In particular
\[
 \|[\Hilb,b]:L^p(\sigma)\to L^p(\lambda)\|
 \lesssim \|b\|_{\BMO_\nu}.
\]
The constants depend only on $p$, the sibling balance constant, and
the weight characteristics.
\end{corollary}
\begin{proof}
Apply Theorem~\ref{sec3:intrinsic-equivalence} at $p$ and $p'$ and use \eqref{s4h:hat-ratio} in \eqref{s4c:p2-norm} to obtain \eqref{s4c:intrinsic-norm}.
For the parent-centered bound, apply Corollary~\ref{s4p:parent-sufficient} to the two oscillation terms in \eqref{s4c:p2-norm} and Proposition~\ref{HatComparability} to the parent jumps in $\beta_I$.
\end{proof}

\section{Direct sparse bounds and quantitative two-weight commutator bounds}\label{sec:direct-sparse}
\subsection{Sparse Domination}
The proofs in this section are heavily inspired by techniques in the homogeneous case developed by Lerner, Ombrosi, and Rivera-R\'{i}os in \cite{LORR2017}. However, they require non-trivial adaptation to make them work in the nonhomogeneous, dyadic setting. Moreover, they readily allow for explicit, quantitative estimates for two-weight operator norms in the Bloom setting.
\begin{theorem}[Direct sparse domination of dyadic commutator] \label{thm:A} 
Let $\mu$ be a locally finite Borel measure in $\R$ such that $\mu$ is atomless and sibling balanced and let $b \in L^1_{loc}(\mu)$. There exists $\eta_0 \in (0,1)$ such that for every $f \in L^{\infty}(\mu)$ compactly supported on $I_0 \in \D$, there exists a dyadic $\eta_0$-sparse family $\mathcal{S}= \mathcal{S}(f,b)$ such that for $\mu$ a.e. $x \in I_0$, 
\begin{equation}
|[\Hilb, b]f(x)| \lesssim \mathcal{E}_{\mathcal{S}, b}(|f|)(x). \label{SparseMain}
\end{equation}
\end{theorem}
\begin{proof}

Given a function $g$, we formally decompose
$$ \Hilb g= \sum_{I \in \D} (S_I-T_I)g, \quad S_I g:= \langle g, h_{I_+} \rangle h_{I_{-}}, \quad T_I g:= \langle g, h_{I_{-}} \rangle h_{I_{+}}.$$ We prove the sparse domination result for the commutator $[\Hilb_{+},b]$ of the operator $\Hilb_{+}:= \sum_{I \in \D} S_I $. The domination of $\Hilb_{-}:= \sum_{I \in \D}- T_I $ is exactly parallel. The remarks about the operator $\Hilb$ being well-defined on $L^1$ functions apply equally to $\Hilb_+$ and $\Hilb_{-}$.

By the weak-type bound for $\Hilb^{\alpha, *}$ and our assumptions on $b$ and $f$, the finite scale truncations 
$$ {[\mathcal H, b]\vphantom{\big]}}_Nf(x):=\sum_{\substack{I \in \D: \\ 2^{-N} \leq |I| \leq 2^N}}\left[ \langle bf, h_{I_{+}} \rangle- b(x) \langle  f, h_{I_{+}} \rangle\right] h_{I_{-}}(x) $$
will converge $\mu$ a.e. as $N \rightarrow \infty$ to $[\Hilb_{+}, b]f$. Therefore, given fixed $f$, it is enough to achieve a uniform sparse domination (with the same sparse collection, sparsity parameter, and implicit constant) for the functions
$ {[\mathcal H, b]\vphantom{\big]}}_Nf(x)$
for all $N \in \mathbb{N}$. To be slightly more precise, the proof will produce a sequence of nested, increasing sparse families $\mathcal{S}_N$ with uniform sparse constants, so we just take $\mathcal{S}:= \bigcup_{N \in \mathbb{Z}_+} \mathcal{S}_N$. In what follows, we abuse notation and just write $\mathcal{S}$, suppressing the dependence on the particular truncation.

 First, we consider the decomposition of ${[\mathcal H, b]\vphantom{\big]}}_N$ into local and non-local parts
\begin{align*}
{[\mathcal H, b]\vphantom{\big]}}_N f(x)  & =\sum_{\substack{I \in \D: \\ 2^{-N} \leq |I| \leq 2^N, \\ I \subseteq I_0}} \left[ \langle bf, h_{I_{+}} \rangle- b(x) \langle  f, h_{I_{+}} \rangle\right] h_{I_{-}}(x)\\
&\quad {}+ \sum_{\substack{I \in \D:\\ 2^{-N} \le |I| \leq 2^N \\ I \supsetneq I_0}} \left[ \langle bf, h_{I_{+}} \rangle- b(x) \langle  f, h_{I_{+}} \rangle\right]  h_{I_{-}}(x)\\
& := {[\mathcal H, b]\vphantom{\big]}}_{N,I_0}f(x)+ {[\mathcal H, b]\vphantom{\big]}}_{N, I_0^c}f(x).
\end{align*}
A straightforward verification reveals ${[\mathcal H, b]\vphantom{\big]}}_{N, I_0^c}f(x) \equiv 0$ on $I_0$, so we only need to consider the local operator ${[\mathcal H, b]\vphantom{\big]}}_{N, I_0}f(x)$, which is given by a finite sum. 

The sparse domination proceeds via a typical iteration argument, with only a small twist at the end. In the first stage of the algorithm, we will construct a sequence $\mathcal{F}_1:=\{I_k\}_{k \in \mathbb{N}}$ of pairwise disjoint dyadic intervals contained in $I_0$. Put $$\mathcal{C}(\mathcal{F}_1):= \{J: J \in \D_1(K)\textnormal{ for some }K \in \mc{F}_0\}.$$ Finally, set $\mathcal{G}_1:=  \mc{F}_1 \cup \mathcal{C}(\mc{F}_1).$ It is important to note that we will iterate the selection procedure on the intervals in $\mc{F}_1$ only, not all the intervals in $\mc{G}_1$.

We will show that there exists $C>0$ so that for a proper selection of the stopping intervals there holds the pointwise sparse bound:
\begin{small}
\begin{align} 
    {|[\mathcal H, b]\vphantom{\big]}}_{N, I_0}f(x)| & \leq C\bigg(\mathbb{E}_{I_0}(|b-b_{\widehat{I_0}}||f|)(x)+ |b(x)-b_{\widehat{I_0}}| \mathbb{E}_{I_0}(|f|)(x) +  \mathcal{E}_{\mathcal{G}_1,b}(|f|)(x)\bigg)\notag\\
&\quad {}+ \sum_{k}|{[\mathcal H, b]\vphantom{\big]}}_{N, I_k}(f\mathbf{1}_{I_k})(x)|.\label{SparseIterate}
    \end{align}
    \end{small}
Moreover, the collection $\mathcal{F}_1$ will satisfy the packing condition

\begin{equation}\label{FixedLevelPack}
\sum_{k} \mu(I_k) < \frac{1}{4} \mu(I_0). 
\end{equation}

    
First, note that by using the cancellation in the commutator, we may write
\begin{equation}
\begin{aligned}
{[\mathcal H, b]\vphantom{\big]}}_{N, I_0}f(x)&={[\Hilb_{+}, (b-b_{\widehat{I_0}}) \mathbf{1}_{I_0}]\vphantom{\big]}}_{N, I_0}f(x)\\
&=\sum_{\substack{I \in \D(I_0): \\ 2^{-N} \leq |I| \leq 2^N} }\left[\langle (b-b_{\widehat{I_0}})f, h_{I_{+}} \rangle- (b(x)-b_{\widehat{I_0}}) \langle  f, h_{I_{+}} \rangle \right] h_{I_{-}}(x).
\end{aligned}
\end{equation}
To form the family $\mathcal{F}_1$, we introduce the following stopping conditions on a dyadic interval $I$:
\begin{enumerate}
    \item $\langle |b-b_{\widehat{I_0}}| |f| \rangle_{I} > C \langle |b-b_{\widehat{I_0}}||f| \rangle_{I_0};  $
    \item $ \langle |f| \rangle_{I} > C \langle |f| \rangle_{I_0}$;
    \item $ \underset{N}{\sup}\left \lvert  \displaystyle\sum_{\substack{J \in \D(I_0): \,\widehat{I} \subsetneq J,\\ 2^{-N} \le |J| \le 2^N}} S_J((b-b_{\widehat{I_0}})f)(x) \right \rvert > C \langle |b-b_{\widehat{I_0}}||f| \rangle_{I_0}$ on $I$;
    \item $\underset{N}{\sup}\left \lvert  \displaystyle\sum_{\substack{J \in \D(I_0): \, \widehat{I} \subsetneq J,\\ 2^{-N} \le |J| \le 2^N}} S_J(f)(x) \right \rvert > C \langle |f| \rangle_{I_0}$ on $I$. 
\end{enumerate}
Note that the last two stopping conditions make sense ($\mu$ a.e.) because $h_{J-}$ is constant on $I$ if $\widehat{I} \subsetneq J$, so the left hand side of the inequality is indeed a constant on $I$.

We then let $\mathcal{F}_1$ denote the collection of maximal dyadic intervals satisfying at least one of (1)-(4). By maximality, $\mathcal{F}_1$ is a pairwise disjoint collection. The packing condition \eqref{FixedLevelPack} is also satisfied, provided $C$ is taken large enough. For (1), (2) one checks directly using the pairwise disjointness of $I_k$ and the stopping conditions, whereas for (3), (4) one uses the \emph{uniform} maximal truncation weak-type estimates for these Haar shifts under the sibling balanced condition. 


Next, we prove \eqref{SparseIterate} holds. We decompose
\begin{align*}
&{[\Hilb_{+}, (b-b_{\widehat{I_0}}) \mathbf{1}_{I_0}]\vphantom{\big]}}_{N, I_0}f(x) = {[\Hilb_{+}, (b-b_{\widehat{I_0}}) \mathbf{1}_{I_0}]\vphantom{\big]}}_{N, I_0}f(x) \mathbf{1}_{I_0 \setminus (\bigcup_k I_k)}(x)\\
&\quad {}+ \sum_k \left( \sum_{\substack{I \in \D(I_0): \, I \cap I_k \neq \emptyset, \\2^{-N} \leq |I| \leq 2^N}} \left[\langle (b-b_{\widehat{I_0}})f, h_{I_{+}} \rangle - (b(x)-b_{\widehat{I_0}}) \langle  f, h_{I_{+}} \rangle \right] h_{I_{-}}(x)\right) \mathbf{1}_{I_k}(x) \\ 
& := A(x)+B(x). 
\end{align*}
By stopping conditions (3) and (4), it is easy to see that
\begin{equation}
|A(x)| \lesssim \mathbb{E}_{I_0}(|b-b_{\widehat{I_0}}||f|)(x)+ |b(x)-b_{\widehat{I_0}}| \mathbb{E}_{I_0}(|f|)(x).
\end{equation}
For $B(x)$, we further split, using cancellation again 
\begin{align*}
B(x) & = \sum_k \left( \sum_{\substack{I \in \D(I_0): \, \widehat{\widehat{I_k}} \subsetneq I, \\ 2^{-N}\leq |I| \leq 2^N}} \left[\langle (b-b_{\widehat{I_0}})f, h_{I_{+}} \rangle - (b(x)-b_{\widehat{I_0}}) \langle  f, h_{I_{+}} \rangle \right] h_{I_{-}}(x)\right) \mathbf{1}_{I_k}(x) \\
& + \sum_k \alpha_{\widehat{\widehat{I_k}}}\left (S_{\widehat{\widehat{I_k}}}(bf)(x)-b(x)S_{\widehat{\widehat{I_k}}}(f)(x) \right ) \mathbf{1}_{I_k}(x)\\
& + \sum_k \alpha_{\widehat{I_k}} \left (S_{\widehat{I_k}}(bf)(x)-b(x)S_{\widehat{I_k}}(f)(x) \right ) \mathbf{1}_{I_k}(x) \\
& + \sum_{k} {[\Hilb_+, b]\vphantom{\big]}}_{N, I_k}(f\mathbf{1}_{I_k})(x)\\
& := B_1(x)+ B_2(x)+ B_3(x)+\sum_{k}{[\Hilb_+, b]\vphantom{\big]}}_{N, I_k}(f\mathbf{1}_{I_k})(x).
\end{align*}
where $\alpha_{\widehat{\widehat{I_k}}},\,\alpha_{\widehat{I_k}} \in \{0,1\}$ depend on the truncation parameter $N$.

By the maximality of $I_k$, there holds 

\begin{equation}
 |B_1(x)| \lesssim    \mathbb{E}_{I_0}(|b-b_{\widehat{I_0}}||f|)(x)+ |b(x)-b_{\widehat{I_0}}| \mathbb{E}_{I_0}(|f|)(x),
\end{equation}
so we only need to control $|B_2(x)|$ and $|B_3(x)|$ to establish \eqref{SparseIterate}. We begin with $|B_2(x)|.$ Each nonzero summand has the form 

$$ [\langle bf, h_{(\widehat{I_k})^s}\rangle- b(x)\langle f, h_{(\widehat{I_k})^s}\rangle ] h_{\widehat{I_k}}(x) \mathbf{1}_{I_k}(x).$$
For ease of notation, let $J_k= (\widehat{I_k})^s$. Then the above display can be written 

$$ \sum_{L \in \text{ch}(J_k)} \frac{\sqrt{m(J_k) m(\widehat{I_k})}}{\mu(I_k)} \cdot \text{sign}(L) \cdot \text{sign}(I_k)\cdot \left(\langle bf \rangle_L-b(x) \langle f \rangle_L \right) \mathbf{1}_{I_k}(x) .$$
To control the two terms in this sum, we must consider some cases.

In the first case, suppose that $L$ is not contained in any dyadic interval $J \in \mathcal{F}_0.$ Then, we subtract the constant $b_{\widehat{I_0}}$ and bound using the stopping condition and the sibling balanced property of $\mu$:

\begin{align*}
& \bigg | \frac{\sqrt{m(J_k) m(\widehat{I_k})}}{\mu(I_k)} \cdot \text{sign}(L) \cdot \text{sign}(I_k)\cdot \left(\langle bf \rangle_L-b(x) \langle f \rangle_L \right) \mathbf{1}_{I_k}(x) \bigg | \\
& \lesssim  \left(\langle |b-b_{\widehat{I_0}}| |f| \rangle_L+|b(x)-b_{\widehat{I_0}}| \langle |f| \rangle_L \right) \mathbf{1}_{I_k}(x) \\
& \lesssim \bigg(\mathbb{E}_{I_0}(|b-b_{\widehat{I_0}}||f|)(x)+ |b(x)-b_{\widehat{I_0}}| \mathbb{E}_{I_0}(|f|)(x) \bigg)\mathbf{1}_{I_k}(x)
    \end{align*}

Summing these terms in $k$ and using the disjointness of the $I_k$ just gives $\mathbb{E}_{I_0}(|b-b_{\widehat{I_0}}||f|)(x)+ |b(x)-b_{\widehat{I_0}}| \mathbb{E}_{I_0}(|f|)(x) $, so these terms are controlled.

In the next case, suppose $L$ is contained in some stopping interval $I_\ell$. Note the maximality of $I_k$ and the definition of $J_k$ forces either $I_\ell=L$ or $I_\ell= J_k$ (or in other words $L$ is the child of a stopping interval), so $L \in \mathcal{G}_1$ always. In either case, putting $K=I_k$ and noting $\widehat{L}=(\widehat{K})^s$, we get the direct bound after subtracting $b_{\widehat{L}}$

\begin{align*}
& \bigg | \frac{\sqrt{m(\widehat{L}) m(\widehat{K})}}{\mu(K)} \cdot \text{sign}(L) \cdot \text{sign}(K)\cdot \left(\langle bf \rangle_L-b(x) \langle f \rangle_L \right) \mathbf{1}_{K}(x) \bigg | \\
& \leq \frac{\sqrt{m(\widehat{L}) m(\widehat{K})}}{\mu(K)}  \bigg(\langle |b-b_{\widehat{L}}| |f| \rangle_L+|b(x)-b_{\widehat{L}}| \langle |f| \rangle_L \bigg) \mathbf{1}_{K}(x). \\
    \end{align*}
After summing on $k$, we see such terms are collectively controlled by the forms $\mathcal{E}_{\mathcal{G}_1,b}^1(|f|)(x)+\mathcal{E}_{\mathcal{G}_1,b}^{1*}(|f|)(x),$ as desired. The term $|B_3(x)|$ is bounded analogously, and we omit the details.

Finally, we iterate this process to achieve the desired domination. For concreteness, in the second step we will iterate on each term ${[\Hilb_+, b]\vphantom{\big]}}_{N,I_k}(f\mathbf{1}_{I_k})(x)$, obtaining a next generation of Carleson intervals $\mc{F}_2$ consisting of the stopping intervals obtained by starting the construction on each interval $I_k$. We will then augment the collection by the children of the intervals in $\mc{F}_2$ to create a collection $\mc{G}_2$, although we will not recurse on all these intervals. In general, we can define Carleson collections inductively for $j \geq 1$ via

$$ \mathcal{F}_{j+1}= \bigcup_{J \in \mathcal{F}_j} \mathcal{B}(J), \quad \mathcal{F}:= \bigcup_{j=1}^{\infty} \mathcal{F}_j, \quad \mc{G}_{j}:=  \mc{F}_j \cup \bigcup_{K \in \mathcal{F}_j} \mc{D}_1(K) , \quad \mathcal{S}:= \{I_0\} \cup \bigcup_{j=1}^\infty \mathcal{G}_j,$$
where $\mathcal{B}(J)$ denotes precisely the pairwise disjoint dyadic intervals contained in $J$ and selected by the stopping algorithm with $J$ serving as the initial interval. We also set
$$ \mc{R}:= \bigcup_{K \in \mathcal{F}} \mc{D}_1(K).$$
Then it is obvious at the $j$th stage of the recursion \eqref{SparseIterate} (applied to each stopping interval lying in $\mc{F}_{j-1}$ to produce a bound by the augmented sparse collection $\mc{G}_{j}$ in place of $I_0$, $\mc{G}_1$ in the first stage) that \eqref{SparseMain} holds. Finally, the family $\mathcal{S}$ is sparse due to the packing conditions in \eqref{FixedLevelPack}. More explicitly, for any dyadic interval $Q \in \mathcal{D}(I_0)$, we have the packing estimate 
\begin{align*}
\sum_{R \in \mathcal{D}(Q) \cap \mathcal{S}}  \mu(R) & \leq  2 \mu(Q)+ \sum_{\substack{R' \in \mathcal{D}(Q) \cap \mathcal{F}:\\ R' \subsetneq Q \text{ maximal} \\ }}\left( \mu(R')+ \sum_{\substack{T \in \mathcal{D}(Q) \cap \mathcal{F}:\\ T \subsetneq R' \\ }} \mu(T) + \sum_{\substack{V \in \mathcal{D}(Q) \cap \mathcal{R}:\\ V \subsetneq R' \\ }} \mu(V) \right) \\ & \leq  2 \mu(Q)+ \frac{8}{3} \sum_{\substack{R' \in \mathcal{D}(Q) \cap \mathcal{F}:\\ R' \subsetneq Q \text{ maximal} \\ }} \mu(R') \leq \frac{14}{3} \mu(Q).
\end{align*} This completes the proof of the sparse domination.   
\end{proof}


\subsection{Sufficient Conditions for Bloom-Type Two-Weight Inequalities}
This section is devoted to proving the following theorem. 
\begin{theorem} \label{Bloom}
Let $\mu$ be sibling balanced and atomless, $1<p<\infty$, suppose  $\sigma, \lambda \in A_p^s$, and let $\nu:= \left(\dfrac{\sigma}{\lambda}\right)^{1/p}$. Additionally, suppose $\nu \in \widehat{A}_2.$ Set $r= \max \{1, \frac{1}{p-1}\}$. Then, if $b \in \BMO_{\nu}$, the commutator $[\Hilb,b]$ is bounded from $L^p(\sigma)$ to $L^p(\lambda)$, and moreover
\begin{equation}
\|[\Hilb, b]\|_{L^p(\sigma) \rightarrow L^p(\lambda)} \lesssim [\nu]_{\widehat{A}_2}\left([\sigma]_{A_p^s}^{r} \,[\lambda]_{A_p}^{r}+ [\sigma]_{A_p}^{r} \,[\lambda]_{A_p^s}^{r} \right)  \, \|b\|_{\BMO_\nu}.
\end{equation}
\end{theorem}
\begin{proof}
Let $\mu, \sigma, \lambda,$ and $\nu$ satisfy the above assumptions, and $b \in \BMO_\nu$. For notational convenience, let $u=\sigma^{1-p'}$, $w=\lambda^{1-p'}$ denote the dual weights. In light of Theorem \ref{thm:A} and density considerations, it suffices to prove (for some fixed sparsity parameter):
\begin{equation}
\|\mathcal{E}_{\mc{S},b}\|_{L^p(\sigma) \rightarrow L^p(\lambda)} \lesssim [\nu]_{\widehat{A}_2}\left([\sigma]_{A_p^s}^{r} \,[\lambda]_{A_p}^{r}+ [\sigma]_{A_p}^{r} \,[\lambda]_{A_p^s}^{r} \right)  \, \|b\|_{\BMO_\nu}. \label{BloomPrimeReduction}
\end{equation}

We accomplish this by bounding each of the commutator sparse forms separately, beginning with $\mathcal{A}_{\mathcal{S},b}$ and $\mathcal{A}_{\mathcal{S},b}^*$. By duality, it is clear that 
\begin{equation*}
\|\mathcal{A}_{\mathcal{S},b}\|_{L^p(\sigma) \rightarrow L^p(\lambda)}=  \|\mathcal{A}_{\mathcal{S},b}^*\|_{L^{p'}(w) \rightarrow L^{p'}(u)}.   
\end{equation*}
 We claim that $\mathcal{A}_{\mathcal{S},b}$ is bounded from $L^p(\sigma)$ to $L^p(\lambda)$ with merely the assumptions that $\sigma, \lambda \in A_p$ and $b \in \BMO_\nu$. In particular, we claim
  \begin{equation}
 \|\mathcal{A}_{\mathcal{S},b}\|_{L^p(\sigma) \rightarrow L^p(\lambda)} \lesssim [\sigma]_{A_p}^{r} \,[\lambda]_{A_p}^{r} \,\|b\|_{\BMO_\nu} \label{eq:NormalSparseBloomEst}
 \end{equation}
 The same argument applied to the adjoint gives the dual estimate for the operator $\mathcal{A}_{\mathcal{S},b}^*$  as well.
 

To prove \eqref{eq:NormalSparseBloomEst}, first note that
\begin{equation*}
\|\mathcal{A}_{\mathcal{S},b}\|_{L^p(\sigma) \rightarrow L^p(\lambda)}= \|M_{\lambda^{1/p}}\, \mathcal{A}_{\mathcal{S},b} \, M_{\sigma^{-1/p}}\|_{L^p \rightarrow L^p}.
\end{equation*}
Take $f$ nonnegative and compactly supported on $I_0$. For $\mu$-a.e. $x \in \R$ we estimate, applying Lemma \ref{lem:OscLemma}:
\begin{align*}
\mathcal{A}_{\mathcal{S},b}(f \sigma^{-1/p})(x)  & \lesssim \sum_{I \in \mathcal{S}} \bigg \langle f \sigma^{-1/p} \cdot  \bigg(\sum_{\substack{R \in \mathcal{D}(I): \\ R \in \mathcal{C}}} \frac{\nu(R)}{\mu(R)} \cdot \bigg(\frac{1}{\nu(R)}\int_R |b-b_{\widehat{R}}|\, d\mu  \bigg) \, \mathbf{1}_R \bigg)   \bigg \rangle_I \mathbf{1}_I(x)\\
& \lesssim \|b\|_{\BMO_\nu} \cdot\sum_{I \in \mathcal{C}}\bigg \langle f \sigma^{-1/p} \cdot  \bigg(\sum_{\substack{R \in \mathcal{D}(I): \\ R \in \mathcal{C}}} \frac{\nu(R)}{\mu(R)}  \, \mathbf{1}_R \bigg)   \bigg \rangle_I \mathbf{1}_I(x)\\
& \leq \|b\|_{\BMO_\nu} \cdot \mathcal{A}_{\mathcal{C}}\,(\nu \cdot \mathcal{A}_{\mathcal{C}}\,(f \sigma^{-1/p}))(x).
\end{align*}
Taking (unweighted) $L^p$ norms and using the pointwise estimate proved above and standard weighted estimates for sparse forms, we get
\begin{align*}
 \| \lambda^{1/p}\cdot  \mathcal{A}_{\mathcal{S},b}(f \sigma^{-1/p})\|_{L^p} = \|\mathcal{A}_{\mathcal{S},b}(f \sigma^{-1/p})\|_{L^p(\lambda)} & 
 \lesssim  \|b\|_{\BMO_\nu}  \|\mathcal{A}_{\mathcal{C}}\,(\nu \cdot \mathcal{A}_{\mathcal{C}}\,(f \sigma^{-1/p}))\|_{L^p(\lambda)} \\
 & \lesssim [\lambda]_{A_p}^{r} \,\|b\|_{\BMO_\nu} \,  \|\nu \cdot \mathcal{A}_{\mathcal{C}}\,(f \sigma^{-1/p})\|_{L^p(\lambda)} \\
 & \lesssim [\lambda]_{A_p}^{r} \,\|b\|_{\BMO_\nu} \| \mathcal{A}_{\mathcal{C}}\,(f \sigma^{-1/p})\|_{L^p(\sigma)} \\
  & \lesssim [\sigma]_{A_p}^{r} \,[\lambda]_{A_p}^{r} \,\|b\|_{\BMO_\nu} \| f \|_{L^p},
\end{align*}
as desired. Now we need to control the other (modified) sparse forms. First, we consider $\mathcal{E}_{\mathcal{S}, b}^{1}$. Again, we have $$\|\mathcal{E}_{\mathcal{S},b}^1\|_{L^p(\sigma) \rightarrow L^p(\lambda)}= \|M_{\lambda^{1/p}}\, \mathcal{E}_{\mathcal{S},b}^1 \, M_{\sigma^{-1/p}}\|_{L^p \rightarrow L^p}.$$ Again, let $f$ be nonnegative and compactly supported on $I_0$. We obtain the following estimate for $\mu$-a.e. $x \in \R$ in a very similar fashion:
\begin{align*}
\mathcal{E}_{\mathcal{S},b}^1(f \sigma^{-1/p})(x)  & \lesssim \|b\|_{\BMO_\nu} \cdot \mathcal{E}_1^{\mathcal{C}}\,(\nu \cdot \mathcal{A}_{\mathcal{C}}\,(f \sigma^{-1/p}))(x).
\end{align*}
Then, since $\sigma, \lambda \in A_p^s$ by hypothesis, we get, using the bound in Proposition \ref{prop:SparseFormWeightedBounds} and then proceeding as before
\begin{align*}
 \| \lambda^{1/p}\cdot  \mathcal{E}_{\mathcal{S},b}^1(f \sigma^{-1/p})\|_{L^p} = \|\mathcal{E}_{\mathcal{S},b}^1(f \sigma^{-1/p})\|_{L^p(\lambda)} & 
 \lesssim  \|b\|_{\BMO_\nu}  \|\mathcal{E}_1^{\mathcal{C}}\,(\nu \cdot \mathcal{A}_{\mathcal{C}}\,(f \sigma^{-1/p}))\|_{L^p(\lambda)} \\
 & \lesssim  [\lambda]_{A_p^s}^{r}\,\|b\|_{\BMO_\nu} \,  \|\nu \cdot \mathcal{A}_{\mathcal{C}}\,(f \sigma^{-1/p})\|_{L^p(\lambda)} \\
  & \lesssim [\sigma]_{A_p}^{r} \, [\lambda]_{A_p^s}^r \,\|b\|_{\BMO_\nu} \| f \|_{L^p}.
\end{align*}

It remains to control the ``adjoint term" $\mathcal{E}_{\mathcal{S}, b}^{1, *}$.
Let $\mathcal{E}_{\mathcal{S}, b}^{1, \dagger}$ denote the integral pairing adjoint operator of $\mathcal{E}_{\mathcal{S}, b}^{1}$, which is given by 
$$ 
\mathcal{E}_{\mathcal{S}, b}^{1, \dagger}f(x)= \sum_{\substack{I,J \in \mathcal{S}\\ \widehat{I}=(\widehat{J})^{s}}} |b(x)-b_{\widehat{J}}| \langle |f|\rangle_I \,\frac{m(\widehat{I})^{1/2} m(\widehat{J})^{1/2}}{\mu(J)} \textbf{1}_J(x) 
. $$
Notice that  $\mathcal{E}_{\mathcal{S}, b}^{1, *} \neq \mathcal{E}_{\mathcal{S}, b}^{1, \dagger}$  , but we can write
\begin{align*}
& \mathcal{E}_{\mathcal{S}, b}^{1, *}f(x)= \sum_{\substack{I,J \in \mathcal{S}\\ \widehat{I}=(\widehat{J})^{s}}} |b(x)-b_{\widehat{I}}| \langle |f|\rangle_I \,\frac{m(\widehat{I})^{1/2} m(\widehat{J})^{1/2}}{\mu(J)} \textbf{1}_J(x) \\
&\leq \mathcal{E}_{\mathcal{S}, b}^{1, \dagger}f(x)+ \sum_{\substack{I,J \in \mathcal{S}\\ \widehat{I}=(\widehat{J})^{s}}} |b_{\widehat{I}}-b_{\widehat{J}}| \langle |f|\rangle_I \,\frac{m(\widehat{I})^{1/2} m(\widehat{J})^{1/2}}{\mu(J)} \textbf{1}_J(x) \\
& \lesssim \mathcal{E}_{\mathcal{S}, b}^{1, \dagger}f(x)+ \sum_{\substack{I,J \in \mathcal{S}\\ \widehat{I}=(\widehat{J})^{s}}} |b_{\widehat{I}}-b_{\widehat{\widehat{I}}}| \langle |f|\rangle_I \,\frac{m(\widehat{I})^{1/2} m(\widehat{J})^{1/2}}{\mu(J)} \textbf{1}_J(x)\\
&\qquad {}+ \sum_{\substack{I,J \in \mathcal{S}\\ \widehat{I}=(\widehat{J})^{s}}} |b_{\widehat{J}}-b_{\widehat{\widehat{J}}}| \langle |f|\rangle_I \,\frac{m(\widehat{I})^{1/2} m(\widehat{J})^{1/2}}{\mu(J)} \textbf{1}_J(x)
\end{align*}
We can estimate the first operator directly by writing 
$$
\|\mathcal{E}_{\mathcal{S}, b}^{1, \dagger}\|_{L^p(\sigma) \rightarrow L^p(\lambda)}= \|\mathcal{E}_{\mathcal{S}, b}^{1}\|_{L^{p'}(w) \rightarrow L^{p'}(u)}= \|M_{u^{1/p'}}\,\mathcal{E}_{\mathcal{S}, b}^{1} M_{w^{-1/p'}}\|_{L^{p'}}
$$
and proceeding via the same argument as before.

For the remaining two terms, note that, by using Proposition \ref{HatComparability}, we get

\begin{align*}
&\sum_{\substack{I,J \in \mathcal{S}\\ \widehat{I}=(\widehat{J})^{s}}} |b_{\widehat{I}}-b_{\widehat{\widehat{I}}}| \langle |f|\rangle_I \,\frac{m(\widehat{I})^{1/2} m(\widehat{J})^{1/2}}{\mu(J)} \textbf{1}_J(x)\\
&\quad\leq \|b\|_{\BMO_\nu}\sum_{\substack{I,J \in \mathcal{S}\\ \widehat{I}=(\widehat{J})^{s}}} \dfrac{\nu(\widehat{I})}{\mu(\widehat{I})} \langle |f|\rangle_I \,\frac{m(\widehat{I})^{1/2} m(\widehat{J})^{1/2}}{\mu(J)} \textbf{1}_J(x) \\
&\quad \leq [\nu]_{\widehat{A_2}} \, \|b\|_{\BMO_\nu}\sum_{\substack{I,J \in \mathcal{S}\\ \widehat{I}=(\widehat{J})^{s}}} \dfrac{\nu(I)}{\mu(I)} \langle |f|\rangle_I \,\frac{m(\widehat{I})^{1/2} m(\widehat{J})^{1/2}}{\mu(J)} \textbf{1}_J(x) \\
&\quad = [\nu]_{\widehat{A_2}} \, \|b\|_{\BMO_\nu}\sum_{\substack{I,J \in \mathcal{S}\\ \widehat{I}=(\widehat{J})^{s}}} \langle \nu \, \mathbb{E}_I(|f|)\rangle_I \,\frac{m(\widehat{I})^{1/2} m(\widehat{J})^{1/2}}{\mu(J)} \textbf{1}_J(x) \\
&\quad \leq [\nu]_{\widehat{A_2}} \, \|b\|_{\BMO_\nu} \,\mathcal{E}_1^{\mathcal{S}}(\nu \,M_{\D}f)(x),
\end{align*}
and the rest follows from straightforward estimates (the weight dependence from the operator $M_{\mathcal{D}}$ is no worse than that of $\mathcal{A}_{\mc{C}}$).
Since, using Proposition \ref{HatComparability} again,
$$ \dfrac{\nu(\widehat{J})}{\mu(\widehat{J})} \leq  [\nu]_{\widehat{A_2}}\, \dfrac{\nu(J)}{\mu(J)} ,$$
we can estimate the second remainder form via the first remainder computation and using duality.
\end{proof}
\begin{remark}
The assumption $\nu\in\widehat A_2$ in Theorem~\ref{Bloom} cannot
be relaxed to $\nu\in A_2^s$. See Proposition~\ref{prop:hat-sharpness}
in the Appendix.
\end{remark}

\section*{AI Declaration}
 Both ChatGPT and Microsoft Copilot (running various models) were used in the research and writing of this paper. The AI models audited the authors' proofs in early drafts and recommended small repairs as well as some genuinely new ideas. The main parts where AI contributed key new ideas are the following: 
 \begin{itemize}
\item AI suggested improvements in some human-generated results. Notably, these included weakening the assumptions in the John-Nirenberg theorem for weighted BMO (Theorem \ref{thm:sec3-intrinsic-jn}). The key idea here suggested by AI was to use the oscillation lemma directly as opposed to relying on a separate stopping-time argument. Also, AI suggested how to use the Carleson transfer in the proof of Theorem \ref{sec3:intrinsic-equivalence} in the case $p \neq 2$, since the $p=2$ case appeals to it directly. 
     \item AI initially generated the counterexamples in the Appendix, which are inspired by the construction in \cite{DLWW} due to the authors.
     \item AI suggested using a logarithmic weight in Example \ref{RHnotHat}, but the construction is due to the authors.
 \end{itemize} 
AI also helped simplify, streamline, and tighten arguments which were initially due to the authors. These smaller edits include:
\begin{itemize}
    \item   AI streamlined an initially human-generated proof of Lemma \ref{lem:OscLemma};
     \item AI helped simplify the authors' original arguments in the sparse domination argument (Theorem \ref{SparseMain}), as well as the Bloom-type bounds (Theorem \ref{Bloom}). It also provided some minor missing technical justifications, as well as an improved quantitative dependence tracking in Theorem \ref{Bloom}.
\end{itemize}
 The authors have carefully reviewed and revised when appropriate all proofs in the manuscript and take full responsibility for their correctness and accuracy, regardless of their origin.  

\section{Appendix}

In this appendix we give two counterexamples. The first shows
that the equivalence of the self-centered seminorms in
Theorem~\ref{sec3:intrinsic-equivalence} can fail if we replace
$\widehat A_2$ by $A_2$, even when $\sigma=\lambda$. The second shows that the assumption $\nu\in\widehat A_2$ in Theorem~\ref{Bloom} cannot be
relaxed to $\nu\in A_2^s$. In fact, the commutator can be unbounded
even for $\sigma=1$ and $b\in\BMO_\nu$.

We use the same measure $\mu$ and symbol $b$ in both examples.
We first describe the construction on a unit dyadic interval $I$.
Fix an integer $N\ge4$ and put $\delta=2^{-N}$.
Following \cite[Proposition~4.12]{DLWW}, we set
\[
 \mu(I_-)=\delta,\qquad \mu(I_+)=1-\delta,\qquad
 b|_I=\delta^{-1/2}\1_{I_-}.
\]
Notice that $\int_I |b|^2\,d\mu=1$, while
$|b_{I_-}-b_{I_+}|=\delta^{-1/2}$ can be made arbitrarily large.

It remains to distribute the mass inside $I_-$ and $I_+$ so that $\mu$
is sibling balanced with constant independent of $N$. Recall that
$m(J)\simeq\min\{\mu(J_-),\mu(J_+)\}$. Thus, to have $m(I_-)\simeq m(I_+)$,
we need the smaller children of $I_-$ and $I_+$ to have comparable mass.
We therefore assign masses $\delta\mu(I_-)$ and $\delta^2\mu(I_+)$
to the right children of $I_-$ and $I_+$, respectively.

Inside each $J\in\{I_-,I_+\}$ we continue to subdivide the left child,
doubling at each step the mass assigned to the right child until it
reaches $\frac 14\mu(J)$. More precisely, take $L=N$ for $J=I_-$ and $L=2N$
for $J=I_+$. Set $J_0=J$ and, for $0\le k\le L-2$, let
\[
 J_{k+1}=(J_k)_-,\qquad E_k=(J_k)_+,\qquad
 \mu(E_k)=2^{k-L}\mu(J).
\]
We distribute the mass uniformly on each $E_k$ and on the remaining
interval $J_{L-1}$, whose mass is
\[
 \mu(J_{L-1})=\mu(J)-\sum_{k=0}^{L-2}\mu(E_k)
             =\bigl(\tfrac12+2^{-L}\bigr)\mu(J).
\]

We now check sibling balance. For $k<L-2$, the smaller child of
$J_{k+1}$ is $E_{k+1}$ and $\mu(E_{k+1})=2\mu(E_k)$. Hence
\[
 m(E_k)=\tfrac14\mu(E_k),\qquad
 \mu(E_k)\le m(J_{k+1})\le2\mu(E_k).
\]
For the last pair, both densities are constant, so
$$m(J_{L-1})/m(E_{L-2})=\mu(J_{L-1})/\mu(E_{L-2})\le3.$$
Thus the sibling balance constant inside $J$ is at most eight.
Finally, since $m(J)=2^{-L}(1-2^{-L})\mu(J)$, we have
\[
 m(I_-)=\delta^2(1-\delta),\qquad m(I_+)=(1-\delta^2)m(I_-).
\]

For each $n\in\mathbb Z$ we carry out the above construction with
$N=|n|+4$ on both children of $[2n,2n+2)$. In this way, unit siblings
have the same $m$-value and all dyadic intervals of length at least
one have mass equal to their length. Thus $\mu$ is atomless and
sibling balanced on $\mathbb R$ with constant at most eight.
Notice also that $\mu$ is not balanced, since $m(I)/m(I_-)=\delta^{-1}$.

\begin{proposition}\label{prop:sec3-ordinary-a2-failure}
There exists $w\in A_2(\mu)\setminus\widehat A_2(\mu)$ such that
\[
 \|b\|_{\bmo_{1,2}}=1,\qquad
 \|b\|_{\bmo_2(w,w)}=\infty.
\]
\end{proposition}
\begin{proof}
On each unit interval $I$ we take $w=\delta^{-1}\1_{I_-}+\1_{I_+}$, so that $w(I_-)=1$.
Since $w(I)=2-\delta$, $w^{-1}\le1$ and $\int_I|b|^2\,d\mu=1$,
summing over unit intervals gives $[w]_{A_2}\le2$ and
$\|b\|_{\bmo_{1,2}}\le1$. Here we used that both $w$ and $b$ are
constant on every proper dyadic subinterval of $I$.
On the other hand, $b_I=\sqrt\delta$, so
\[
 \int_I|b-b_I|^2\,d\mu=1-\delta,\qquad
 \frac1{w(I)}\int_I|b-b_I|^2w\,d\mu
 \ge\frac{(1-\delta)^2}{\delta(2-\delta)}.
\]
Letting $\delta\to0$ gives the two assertions on $b$.
Finally, $w\notin\widehat A_2$ since $$\langle w\rangle_{I_-}/\langle w\rangle_I
=1/(\delta(2-\delta))\to\infty.$$ 
\end{proof}

\begin{proposition}\label{prop:hat-sharpness}
There exists $\lambda\in A_2^s(\mu)$ such that, setting $\sigma=1$
and $\nu=\lambda^{-1/2}$, we have
\[
 \nu\in A_2^s(\mu)\setminus\widehat A_2(\mu),\qquad
 b\in\BMO_\nu,\qquad
 \|[\Hilb,b]:L^2(\mu)\to L^2(\lambda)\|=\infty.
\]
\end{proposition}
\begin{proof}
We first observe that, since $bh_{I_-}=\delta^{-1/2}h_{I_-}$ and $bh_{I_+}=0$,
\[
 [\Hilb,b]h_{I_-}=\operatorname{sign}(I_-)\delta^{-1/2}h_{I_+}.
\]
Thus, taking $\lambda=1$ on $I_+$ for each unit interval $I$, we get
\[
 \frac{\|[\Hilb,b]h_{I_-}\|_{L^2(\lambda)}}{\|h_{I_-}\|_{L^2(\mu)}}
 =\delta^{-1/2}\longrightarrow\infty.
\] Therefore, it remains to show that we can construct $\lambda$ on $I_-$ so that  $\lambda^{-1/2}=\nu\in A_2^s(\mu)\setminus\widehat A_2(\mu)$ and $
 b\in\BMO_\nu.$

We now explain the choice of $\lambda$ on $I_-$. Recall the construction
of $\mu$ with $J_0=I_-$. Since $$\int_{I_-}|b-b_I|\,d\mu=\sqrt\delta(1-\delta),$$
we need $\nu(I_-)\gtrsim\sqrt\delta$. This follows by taking
$\lambda=\delta$ on $J_{N-1}$, since $\mu(J_{N-1})\ge\delta/2$. 

On the other hand, the $A_2^s$ condition for $\lambda$ requires
$\int h_{I_-}^2\lambda^{-1}\,d\mu\lesssim1$, as $\lambda=1$ on $I_+$.
Since $\int_{E_0}h_{I_-}^2\,d\mu=1-\delta$, we take $\lambda=1$ on
$E_0$ and
\[
 \lambda|_{E_k}=c_k:=\max\{4^{-k},\delta\},\quad 0\le k\le N-2,
 \qquad \lambda|_{J_{N-1}}=\delta.
\]

With this choice, $\int_{I_-}|b-b_I|\,d\mu\le2\nu(I_-)$ and
$|b-b_I|=\sqrt\delta$ on $I_+$. On proper dyadic subintervals of $I_-$
or $I_+$ the parent-centered oscillation vanishes. For $|J|\ge1$,
both $b_J$ and $b_{\widehat J}$ are at most $1/4$. Since $b\ge0$
and $\nu\ge1$, we obtain $\|b\|_{\BMO_\nu}\le2$. Moreover, $E_0=(I_-)_+$ and
\[
 \langle\nu\rangle_{I_-}\langle\nu^{-1}\rangle_{E_0}
 =\frac{\nu(I_-)}{\delta}\ge\frac1{2\sqrt\delta},
\]
so $\nu\notin\widehat A_2$.

It remains to check the $A_2^s$ conditions. We first verify that
$\lambda\in A_2$. Since $\mu(E_k)=2^k\delta^2$, we have
\[
 \lambda(I_-)\le\delta\mu(I_-)+\sum_{k=0}^{N-2}4^{-k}\mu(E_k)
 \le3\delta^2.
\]
Thus $\langle\lambda\rangle_{J_k}\le6\delta$ and
$\langle\lambda^{-1}\rangle_{J_k}\le\delta^{-1}$ for every $k$.
On all other proper dyadic subintervals of $I$ the weight is constant.
Since $\langle\lambda\rangle_I\le1$ and $\langle\lambda^{-1}\rangle_I\le2$,
the same bounds hold on larger intervals. Hence $[\lambda]_{A_2}\le6$.

For the off-diagonal terms in Definition~\ref{RevisedSibClass}, put
$H_J=\int h_J^2\lambda\,d\mu$ and $G_J=\int h_J^2\lambda^{-1}\,d\mu$.
It suffices to bound $H_J G_{J^s}$ uniformly in $J$. Indeed, if
$\widehat K=J$ and $\widehat L=J^s$, then
\[
 a_2(K,L)\langle\lambda\rangle_K\langle\lambda^{-1}\rangle_L
 =\int_K h_J^2\lambda\,d\mu\int_L h_{J^s}^2\lambda^{-1}\,d\mu
 \le H_J G_{J^s}.
\]
Since $\delta\le\lambda\le c_k$ on $J_k$ and
$\int_{J_{k+1}} h_{J_k}^2\,d\mu=\mu(E_k)/\mu(J_k)\le2^{k+1}\delta$,
we obtain
\[
 H_{J_k}\le c_k,\qquad
 G_{J_k}\le c_k^{-1}+2^{k+1}\le3c_k^{-1},
\]
where we used $c_k\le2^{-k}$. Thus for $k<N-2$,
\[
 H_{E_k}G_{J_{k+1}}\le 3c_k/c_{k+1}\le12,\qquad
 H_{J_{k+1}}G_{E_k}\le c_{k+1}/c_k\le1.
\]
For the last pair both products equal one, since $c_{N-2}=\delta$.
For $I_-$ and $I_+$ the bounds follow from $c_0=1$ and $H_{I_+}=G_{I_+}=1$.
On each unit interval $I$ we have
$H_I=(1-\delta)\langle\lambda\rangle_{I_-}+\delta\le4\delta$
and $G_I\le\delta^{-1}$. Unit siblings have the same $\delta$, and
at larger scales the children have equal mass, so the estimates for
the ordinary averages apply. All remaining pairs lie in intervals
of constant weight. This proves $[\lambda]_{A_2^s}\le12$.

Finally, since $a_2(K,L)=a_2(L,K)\le1$, Cauchy--Schwarz gives
\[
 a_2(K,L)\langle\nu\rangle_K\langle\nu^{-1}\rangle_L
 \le\bigl(a_2(L,K)\langle\lambda\rangle_L
                 \langle\lambda^{-1}\rangle_K\bigr)^{1/2}
 \le\sqrt{12}.\qedhere
\]
\end{proof}

\bibliographystyle{alpha}
\bibliography{sources}

@article{CAPW,
  author  = {Conde Alonso, Jos\'e M. and Pipher, Jill and Wagner, Nathan A.},
  title   = {Balanced measures, sparse domination and complexity-dependent weight classes},
  journal = {Math. Ann.},
  volume  = {391},
  number  = {2},
  year    = {2025},
  pages   = {2209--2253},
  doi     = {10.1007/s00208-024-02961-2}
}

@misc{GL2026,
  author  = {Gon{\c{c}}alves, Francisco and Lorist, Emiel},
  title   = {Sharp mixed {$A_p$--$A_\infty$} estimates for sparse operators on filtered and nonhomogeneous measure spaces},
  year    = {2026},
  eprint  = {2609.20531},
  archivePrefix = {arXiv},
  primaryClass = {math.CA},
  note    = {arXiv:2609.20531},
  url     = {https://arxiv.org/abs/2609.20531}
}

@article {HLS2025,
    AUTHOR = {H{\"a}nninen, Timo S. and Lorist, Emiel and Sinko, Jaakko},
     TITLE = {Weighted {$L^p\to L^q$}-boundedness of commutators and
              paraproducts in the {B}loom setting},
   JOURNAL = {J. Math. Pures Appl. (9)},
  FJOURNAL = {Journal de Math\'ematiques Pures et Appliqu\'ees. Neuvi\`eme
              S\'erie},
    VOLUME = {203},
      YEAR = {2025},
     PAGES = {Paper No. 103772, 42},
}

@article{LSMP,
  title={Dyadic harmonic analysis beyond doubling measures},
  author={L{\'o}pez-S{\'a}nchez, Luis Daniel and Martell, Jos{\'e} Mar{\'\i}a and Parcet, Javier},
  journal={Advances in Mathematics},
  volume={267},
  pages={44--93},
  year={2014},
  publisher={Elsevier}
}

@article {TTV15,
    AUTHOR = {Thiele, Christoph and Treil, Sergei and Volberg, Alexander},
     TITLE = {Weighted martingale multipliers in the non-homogeneous setting
              and outer measure spaces},
   JOURNAL = {Adv. Math.},
  FJOURNAL = {Advances in Mathematics},
    VOLUME = {285},
      YEAR = {2015},
     PAGES = {1155--1188},
      ISSN = {0001-8708,1090-2082},
   MRCLASS = {42B20 (42B35 47A30)},
  MRNUMBER = {3406523},
MRREVIEWER = {Alexander\ B.\ Reznikov},
       DOI = {10.1016/j.aim.2015.08.019},
       URL = {https://doi.org/10.1016/j.aim.2015.08.019},
}

@article{Lacey_2017,
   title={An elementary proof of the {$A_2$} bound},
   volume={217},
   ISSN={1565-8511},
   url={http://dx.doi.org/10.1007/s11856-017-1442-x},
   DOI={10.1007/s11856-017-1442-x},
   number={1},
   journal={Israel Journal of Mathematics},
   publisher={Springer Science and Business Media LLC},
   author={Lacey, Michael T.},
   year={2017},
   pages={181--195} }

@article{Hanninen18,
  author  = {H{\"a}nninen, Timo S.},
  title   = {Equivalence of sparse and {Carleson} coefficients for general sets},
  journal = {Ark. Mat.},
  year    = {2018},
  volume  = {56},
  number  = {2},
  pages   = {333--339},
  doi     = {10.4310/ARKIV.2018.v56.n2.a8}
}

@article{Tre13,
  author  = {Treil, Sergei},
  title   = {Commutators, paraproducts and {BMO} in non-homogeneous martingale settings},
  journal = {Rev. Mat. Iberoam.},
  year    = {2013},
  volume  = {29},
  number  = {4},
  pages   = {1325--1372},
  doi     = {10.4171/RMI/759}
}

@article{BBDPW,
  author  = {Benito-de la Cigo{\~n}a, Fernando and Borges, Tainara and
             D'Emilio, Francesco and Pasquariello, Marcus and
             Wagner, Nathan A.},
  title   = {Matrix weighted {$L^p$} estimates in the nonhomogeneous setting},
  journal = {Advances in Mathematics},
  volume  = {492},
  year    = {2026},
  pages   = {Paper No. 110911},
  doi     = {10.1016/j.aim.2026.110911},
  url     = {https://doi.org/10.1016/j.aim.2026.110911},
  eprint  = {2506.15570},
  archivePrefix = {arXiv},
  primaryClass  = {math.CA}
}

@article {BCAPW25,
    AUTHOR = {Borges, Tainara and Conde Alonso, Jos\'e{} M. and Pipher, Jill
              and Wagner, Nathan A.},
     TITLE = {Commutator estimates for {H}aar shifts with general measures},
   JOURNAL = {J. Funct. Anal.},
  FJOURNAL = {Journal of Functional Analysis},
    VOLUME = {289},
      YEAR = {2025},
    NUMBER = {5},
     PAGES = {Paper No. 110945, 35},
       DOI = {10.1016/j.jfa.2025.110945},
}

@article {CRW1976,
    AUTHOR = {Coifman, R. R. and Rochberg, R. and Weiss, Guido},
     TITLE = {Factorization theorems for {H}ardy spaces in several
              variables},
   JOURNAL = {Ann. of Math. (2)},
  FJOURNAL = {Annals of Mathematics. Second Series},
    VOLUME = {103},
      YEAR = {1976},
    NUMBER = {3},
     PAGES = {611--635},
}

@article{HLW16,
  author  = {Holmes, Irina and Lacey, Michael T. and Wick, Brett D.},
  title   = {{Bloom}'s inequality: commutators in a two-weight setting},
  journal = {Arch. Math. (Basel)},
  year    = {2016},
  volume  = {106},
  number  = {1},
  pages   = {53--63},
  doi     = {10.1007/s00013-015-0840-8}
}

@article {HF2023,
    AUTHOR = {Holmes Fay, Irina and Fragkiadaki, Valentia},
     TITLE = {Paraproducts, {B}loom {BMO} and sparse {BMO} functions},
   JOURNAL = {Rev. Mat. Iberoam.},
  FJOURNAL = {Revista Matem\'atica Iberoamericana},
    VOLUME = {39},
      YEAR = {2023},
    NUMBER = {6},
     PAGES = {2079--2118},
}

@article {DKPS2023,
    AUTHOR = {Domelevo, K. and Kakaroumpas, S. and Petermichl, S. and Soler
              i Gibert, O.},
     TITLE = {Dyadic lower little {BMO} estimates},
   JOURNAL = {Publ. Mat.},
  FJOURNAL = {Publicacions Matem\`atiques},
    VOLUME = {67},
      YEAR = {2023},
    NUMBER = {2},
     PAGES = {661--685},
}

@misc{DP2023,
      title={The dyadic and the continuous {Hilbert} transforms with values in {Banach} spaces}, 
      author={Komla Domelevo and Stefanie Petermichl},
      year={2023},
      eprint={2212.00090},
      note={arXiv:2212.00090},
      archivePrefix={arXiv},
      primaryClass={math.FA},
      url={https://arxiv.org/abs/2212.00090}, 
}

@article {LORR2017,
    AUTHOR = {Lerner, Andrei K. and Ombrosi, Sheldy and Rivera-R\'ios,
              Israel P.},
     TITLE = {On pointwise and weighted estimates for commutators of
              {C}alder\'on-{Z}ygmund operators},
   JOURNAL = {Adv. Math.},
  FJOURNAL = {Advances in Mathematics},
    VOLUME = {319},
      YEAR = {2017},
     PAGES = {153--181},
}

@misc{DLWW,
  author = {D'Emilio, Francesco and Lin, Yongxi and Wagner, Nathan A. and Wick, Brett D.},
  title  = {Paraproduct sparse bounds and commutator characterizations without doubling},
  year   = {2026},
  eprint = {2510.26505v2},
  archivePrefix = {arXiv},
  primaryClass = {math.CA},
  note   = {arXiv:2510.26505v2},
  url    = {https://arxiv.org/abs/2510.26505v2}
}

@article{Bloom85,
  author  = {Bloom, Steven},
  title   = {A commutator theorem and weighted {BMO}},
  journal = {Trans. Amer. Math. Soc.},
  volume  = {292},
  number  = {1},
  year    = {1985},
  pages   = {103--122},
  doi     = {10.1090/S0002-9947-1985-0805955-5}
}

@article{DIPTV19,
  author  = {Domelevo, Komla and Ivanisvili, Paata and Petermichl, Stefanie
             and Treil, Sergei and Volberg, Alexander},
  title   = {On the failure of lower square function estimates in the non-homogeneous weighted setting},
  journal = {Math. Ann.},
  volume  = {374},
  number  = {3--4},
  year    = {2019},
  pages   = {1923--1952},
  doi     = {10.1007/s00208-018-1787-4}
}

@article{HLW17,
  author  = {Holmes, Irina and Lacey, Michael T. and Wick, Brett D.},
  title   = {Commutators in the two-weight setting},
  journal = {Math. Ann.},
  year    = {2017},
  volume  = {367},
  number  = {1--2},
  pages   = {51--80},
  doi     = {10.1007/s00208-016-1378-1}
}

@article{Hanninen17,
  author  = {H{\"a}nninen, Timo S.},
  title   = {Remark on median oscillation decomposition and dyadic point wise domination},
  journal = {Houston J. Math.},
  year    = {2017},
  volume  = {43},
  number  = {1},
  pages   = {183--197},
  url     = {https://arxiv.org/abs/1502.05942}
}

@article{LT18,
  author  = {Lai, Jingguo and Treil, Sergei},
  title   = {Two weight {$L^p$} estimates for paraproducts in non-homogeneous settings},
  journal = {J. Funct. Anal.},
  year    = {2018},
  volume  = {275},
  number  = {1},
  pages   = {45--72},
  doi     = {10.1016/j.jfa.2017.11.008}
}
\end{document}